\documentclass[11pt]{article}

\usepackage[margin=1in]{geometry}
\usepackage{mainsty}
\usepackage{authblk}

\usepackage{subcaption}

\usepackage{tikz}
\usetikzlibrary{calc,fit,positioning}

\newcommand{\HD}{\textcolor{red}}

\title{A Graph Based Two-Sample Test Using Martingales}

\author{Holger Dette}
\author{Rahul Raphael Kanekar\thanks{Corresponding author. Email: \href{mailto:rahul.kanekar@rub.de}{rahul.kanekar@rub.de}} }
\author{Marius Kroll}

\affil{Faculty of Mathematics, Ruhr University Bochum}

\begin{document}

\maketitle

\begin{abstract}
Graph-based tests provide a flexible nonparametric approach to the multivariate two-sample problem. However, the calibration of such tests often relies on permutation procedures or on asymptotic approximations of the permutation distribution. In this paper, we propose a nearest-neighbor-based two-sample test that exploits an inherent martingale structure and provides a simple variance estimator. We establish that the studentized statistic converges to a standard Gaussian distribution under the null hypothesis, and that the resulting test is consistent against fixed alternatives. We investigate the finite-sample performance of the proposed test through numerical experiments on synthetic and real data.
\end{abstract}

\section{Introduction}

The two-sample testing problem is a fundamental problem in statistics, concerned with determining whether two independent samples arise from the same underlying distribution. Given independent samples \(X_1,\ldots,X_n\) from \(F\) and \(Y_1,\ldots,Y_m\) from \(G\), the objective is to test the hypotheses

\begin{align}
    \label{det0} 
    H_0:F=G \qquad \text{versus} \qquad H_1 : F\neq G,
    \end{align}
where \(F, G\) is a pair of distributions defined on a common underlying space. At its core, the two-sample problem boils down to deciding whether two datasets differ in a meaningful way. As such, methods employed to tackle the two-sample problem are directly relevant to other statistical problems including distribution shift detection, goodness-of-fit testing, and change-point detection.

A substantial literature has developed around nonparametric approaches to this problem. Classical procedures such as the Kolmogorov--Smirnov test \citep{smirnov1939estimation}, the Mann--Whitney test \citep{mann1947test}, and the Anderson--Darling test \citep{andersondarling1952} were developed for univariate distributions. For the multivariate setting, early work centred around using interpoint distances within the sample \citep{weiss1960twosampletests,bickelpvariate1969,bickelbreimangoodnessoffit1983}. A closely related class of tests uses geometric graphs to construct a test statistic \citep{friedmanrafskytest,henze1988multivariate,rosenbaum2005exact2sampletest,biswas2014distribution}. Two-sample tests targeting distances between probability measures is an alternate line of research. This includes approaches based on the energy distances \citep{baringhaus2004new,szekely2004testing,aslan2005new}, the kernel maximum mean discrepancy \citep{gretton2005measuringHSIC,gretton2006kernel,song2024generalized,chatterjee2024kernelconditional}, the Wassersein distances \citep{ramdas2017wasserstein,sommerfeldmunkwasserstein2018,wangwasserstein2022} and ball divergence \citep{pan2018ball,banerjee2025high}.

Our work is particularly related to the class of \textit{graph-based two-sample tests}. These procedures construct a similarity graph \(\Gscr\) with the vertex set being the pooled sample \(X_1, \ldots, X_n, Y_1, \ldots, Y_m\). Many commonly used graphs are constructed by optimizing a criterion involving pairwise distances over a specified family of graphs. The classical Friedman--Rafsky test (\cite{friedmanrafskytest}) for instance, uses the minimum spanning tree, obtained by minimizing the total edge length over all spanning trees on the pooled observations. Other graph constructions considered in the literature include nearest-neighbor graphs \citep{schilling1986multivariatetwosampletest,henze1988multivariate}, optimal bipartite matchings \citep{rosenbaum2005exact2sampletest}, regular spanning graphs \citep{ruth2014new}, and Hamiltonian cycles \citep{biswas2014distribution}. Typically, the test statistic measures the number of edges connecting points from the two different samples and rejects the null when this count is too small. The underlying intuition is that observations from the same distribution should tend to be closer to one another, so that relatively few edges connecting the two groups provide evidence against the null hypothesis. To calibrate the rejection threshold, one can use a permutation test or Gaussian approximations of the permutation distribution \citep{henze1999multivariate,bhattacharya2020detectionthresholds,athreya2026third}.

In this paper, we introduce a new framework for graph-based two-sample testing that exploits a sequential construction of the test statistic. Instead of constructing a similarity graph on the entire pooled sample, we use previously
processed observations to define a nearest-neighbor score
and evaluate this score on new observations from the two
populations. Under the null hypothesis, the resulting score
differences form a martingale difference sequence.
This construction substantially simplifies the calibration
of the test: the variance under the null hypothesis can be
estimated directly from the squared score differences,
requiring neither repeated permutations of the sample labels
nor the computation of graph-specific variance expressions,
as typically needed for Gaussian approximations to the
permutation distribution of conventional graph-based test
statistics. Under suitable regularity conditions, we establish
that the resulting self-normalized statistic is asymptotically
standard normal under the null hypothesis and that the test
is consistent against general fixed alternatives.

Recent works including \cite{chen2017new,ruth2014new,kanekar2026power} have shown empirically and theoretically that the edge density of the graph chosen in a two-sample test can be used as a tuning parameter to boost the power of the test.  However, the choice of an appropriate edge density remains a challenging problem, as it may depend on the
particular alternative under consideration.
In contrast to conventional nearest-neighbor tests, which use
the same neighborhood size for all observations, our sequential
construction allows the neighborhood size $k_i$ to vary across
different stages of the procedure. This provides a natural way
of incorporating information from different local scales into
a single test statistic without complicating its calibration.

The remaining paper is structured as follows. \Cref{section::description of new two sample test} serves as an extension of the introduction where we define the test and discuss the martingale property central to its motivation. In \Cref{section::comparison with relate two-sample tests} we contrast the important properties of the proposed test with those of existing graph-based two-sample tests. The main theoretical results of the paper are \Cref{theorem::asymptotic null distribution} which provides the limiting null distribution of the test statistic, and \Cref{theorem::consistency of the test against fixed alternatives} which proves the consistency of the test against fixed alternatives. These are proved in \Cref{section::asymptotic null distribution} and \Cref{section::consistency against general alternatives}, respectively. In \Cref{section::unequal sample sizes} we discuss some of the flexibility provided by the new approach and how it helps in adapting the proposed test to more general settings. A power study on synthetic data is given in \Cref{section::power on synthetic data}, and \Cref{section::real data experiment} contains a real data experiment.

\section{A new two-sample test based on nearest neighbors}

\label{section::description of new two sample test}

Suppose we observe independent samples \((X_1, Y_1), \ldots, (X_n, Y_n)\) with \(X_1,\ldots,X_n\) and \(Y_1,\ldots,Y_n\) respectively i.i.d from distributions \(F\) and \(G\) on \(\mathbb R^d\), with the two collections independent of each other. The proposed test processes the pairs sequentially, using the data from preceding time steps to construct a nearest-neighbor score. For \(1\leq i\leq n\), let
\[
\mathcal D_i:=\{X_1, Y_1, \ldots, X_i, Y_i\}
\]
denote the pooled observations up to time \(i\). For each \(i\geq2\), let \(k_i\) be a prescribed number of neighbors, with \(1\leq k_i\leq2(i-1)\), and define \(g_i(x)\) to be the number of observations from the first sample among the \(k_i\) nearest neighbors of \(x\) in \(\mathcal D_{i-1}\), where nearest neighbors are determined using Euclidean distance. We construct the accumulated nearest-neighbor score
\begin{equation}
T_n=\frac1n\sum_{i=2}^n B_i,
\label{eq::definition of numerator T_n}
\end{equation}
where 
\begin{equation}
    \label{eq::definition of numerator T_nA}
B_i=\frac{g_i(X_i)-g_i(Y_i)}{k_i}.
\end{equation}
Thus, \(B_i\) compares the proportions of first-sample nearest neighbors of the two new observations, using only the information available from previous time steps.

The sequential construction and the definition of \(B_i\) as a difference gives rise to a martingale structure under the null hypothesis. More specifically, let \(\mathcal F_i=\sigma(X_1,Y_1,\ldots,X_i,Y_i)\) denote the information available up to time \(i\). Since the function \(g_i\) depends only on the historical sample \(\mathcal D_{i-1}\), it is completely determined by \(\mathcal F_{i-1}\). Indeed, conditional on \(\Fcal_{i-1}\) it is a simple function on \(\R^d\) taking integer values on the set \(\{0, k_i\}.\) Under the null hypothesis \(F=G\), the observations \(X_i\) and \(Y_i\) are independent of \(\mathcal F_{i-1}\) and have identical conditional distributions. Consequently,

\[
\mathbb E[B_i\mid\mathcal F_{i-1}]=0,
\qquad i=2,\ldots,n,
\]
and \(\{B_i\}_{i=2}^n\) thus forms a bounded martingale difference sequence under the null hypothesis. This property is a crucial feature of our construction, and it permits a simple way of calibrating \(T_n\) to test the null. The martingale difference property implies that under \(H_0\)
\[
\operatorname{Var}(T_n)
=
\frac1{n^2}\sum_{i=2}^n\mathbb E[B_i^2],
\]
which  motivates the (unbiased) variance estimator
\begin{equation}
\label{variancest}
\sigma_n^2:=\frac1{n^2}\sum_{i=2}^n B_i^2.
\end{equation}
Under suitable regularity conditions on the underlying distributions \(F, G\) and the sequence \(\{k_i\}_2^n\), \Cref{theorem::asymptotic null distribution} establishes that

\[
\frac{T_n}{\sigma_n}\overset{d}{\longrightarrow}
\normal(0,1)
\]
under the null hypothesis, as \(n\to\infty\). We therefore propose to reject the null hypothesis when

\begin{equation}
\label{eq::definition of the rejection criterion}
\frac{T_n}{\sigma_n}>z_{1-\alpha},
\end{equation}
where \(z_{1-\alpha}\) denotes the \((1-\alpha)\)-quantile of the standard normal distribution. The resulting test has  asymptotic level \(\alpha\).

\begin{figure}[t]

\centering

\includegraphics[width = 0.7\linewidth]{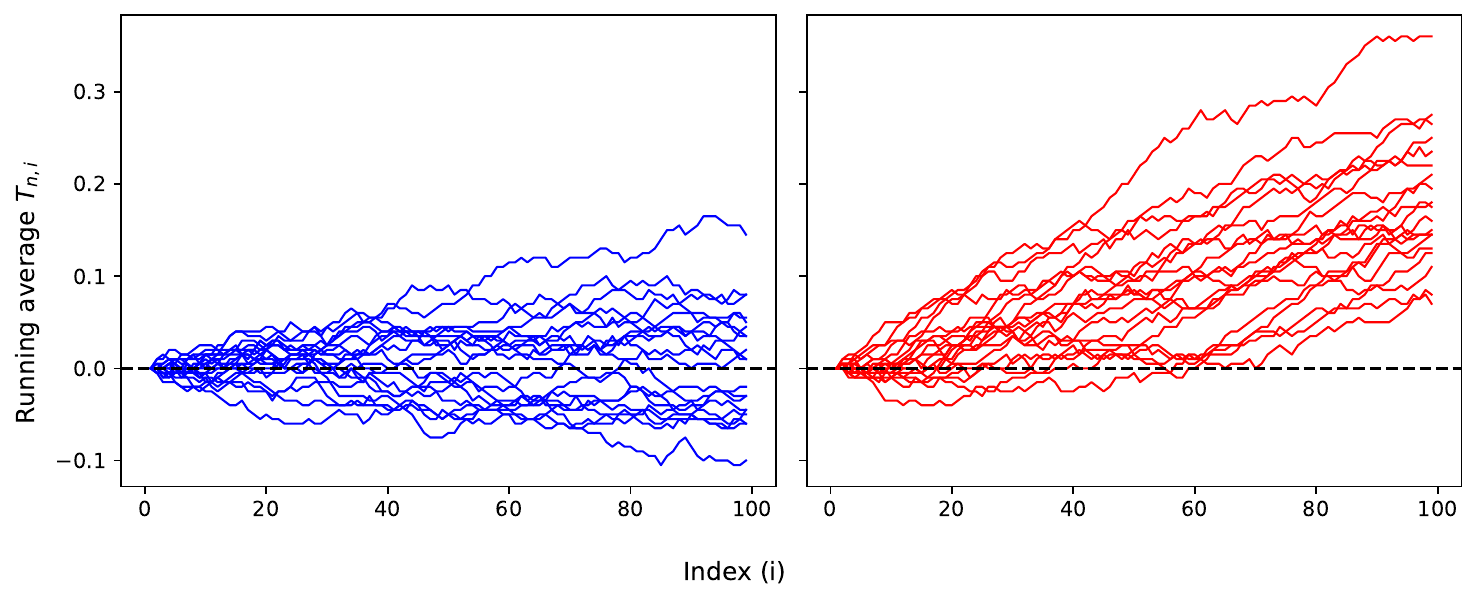}

\caption{Comparison of the trajectory of the running average \(T_{n,i}\) of \(\{B_i\}_2^n\) under the null (left) and the alternative (right) in the normal location family. Sample size is \(n=100\) and number of nearest-neighbors is \(k=2\).}

\label{fig::null and alternate initial comparison}
\end{figure}

The 1-sided rejection criterion in \eqref{eq::definition of the rejection criterion} is motivated by the behavior of the statistic \(T_n\) under the alternative \(F \not = G\). Consider a specific example. Suppose \(F\) and \(G\) are multivariate normal distributions with the same covariance matrices but different means. If the centers of \(F\) and \(G\) are far apart, then an observation from \(F\) is on average more likely to have neighbors from the first sample than an observation from \(G\). This means, we generally expect \(g_i(X_i)\) to be greater than \(g_i(Y_i)\) which will cause the difference \(B_i\) to exhibit a positive drift. In contrast, under the null we expect the difference \(B_i\) to fluctuate around zero. In \Cref{fig::null and alternate initial comparison} we compare the trajectory \(\{(i,T_{n,i})\}_{i=2}^n\) of the running averages

\[T_{n,i} = \frac{1}{i} \sum_{j=2}^i B_i, \qquad 2\leq i\leq n,\]
under the null and alternative in the normal location family described above. Here, the collection \(\{B_i\}_{i=2}^n\) is as defined in \eqref{eq::definition of numerator T_n}. The trajectories under the alternative exhibit a clear positive drift, which support the heuristic described above.

While this example specifically looks at a location alternative, the sum \(T_n\) has a positive drift under much more general conditions. We show in \Cref{proposition::limiting value of T_n under the alternate}  that, under suitable regularity conditions, the statistic \(T_n\) converges in probability to a distance  between the distribution functions  \(F\) and \(G\), which is strictly positive if and only if \(F\neq G\). As a consequence the decision rule   \eqref{eq::definition of the rejection criterion} defines a consistent  as shown in \Cref{theorem::consistency of the test against fixed alternatives}.

As a brief aside, we point out that martingale-based constructions of hypothesis tests have recently also been investigated in contexts different from graph-based statistics. In \citep{chatterjee2025martingale} the authors propose a two-sample test statistic which can be written as a sum of martingale differences. Instead of nearest-neighbors scores, their approach is based on sequentially constructing an estimate of the kernel MMD witness function. A different line of work is the testing-by-betting framework which is also centered around sequential accumulation of evidence against the null, and uses supermartingales to calibrate the test in order to achieve anytime-valid inference \citep{shaferTestingbybetting,waudbysmith2022estimatingmeansboundedrandom,shekhar2023nonparametric}.

\subsection{Comparison with related two-sample tests}

\label{section::comparison with relate two-sample tests}

The test introduced in the previous section is closely related to the wider class of \textit{graph based two-sample tests}. To see this connection, we can start by comparing the proposed test statistic to the following test of \cite{henze1988multivariate}, based on nearest neighbors graph. Let \( \Xcal := \{X_1, \dots, X_{n_1}\}\) i.i.d from \(F\) and \(\Ycal := \{Y_1, \dots, Y_{n_2}\}\) i.i.d from \(G\) denote the samples from two distributions. \cite{henze1988multivariate} suggested using the test statistic

\begin{align*}
T_{n,k} ~ := ~ &\frac{1}{k(n_1 + n_2)} \sum_{i=1}^{n_1}\sum_{j=1}^{n_2} \indicator\{\text{\(X_i\) is a \(k\)-NN of \(Y_j\) in \(\Xcal \cup \Ycal\)}\}\\
 & + \frac{1}{k(n_1 + n_2)} \sum_{i=1}^{n_1} \sum_{j=1}^{n_2}\indicator\{\text{\(Y_j\) is a \(k\)-NN of \(X_i\) in \(\Xcal \cup \Ycal\)}\},    
\end{align*}
where \(k\in \N\) denotes the number of nearest neighbors considered for each point. The two statistics, \(T_{n,k}\) defined above and \(T_n\) defined in the previous section, both consider specific edge counts in the \(k\)-nearest neighbor graph. The above definition shows that \(T_{n,k}\) equals  the proportion of cross-sample edges in the \(k\)-NN graph constructed on the pooled sample \(\Xcal \cup \Ycal.\) By changing the underlying graph, one obtains a general graph based two-sample test, defined as follows.

A graph functional \(\Gscr\) is a function which given any finite subset \(S \subset \R^d\) produces a graph \(\Gscr(S)\) with the vertex set \(S.\) Given the samples \(\Xcal\) and \(\Ycal\) from two distributions, the two-sample statistic \(T_n^\Gscr\)  based on \(\Gscr\) is defined as

\begin{align}
T_n^\Gscr := \frac{1}{|E(\Gscr(\Xcal \cup \Ycal))|}\sum_{i=1}^{n_1}\sum_{j=1}^{n_2}( & \indicator\{(X_i, Y_j)\in E(\Gscr(\Xcal \cup \Ycal))\} \notag\\
&+ \indicator\{(Y_j, X_i)\in E(\Gscr(\Xcal \cup \Ycal))\}).
\label{eq::graph based two sample statistic}
\end{align}
Our proposed test is closely related to existing graph-based two-sample tests. As defined above, the graph based statistics count the number of cross-sample edges. The statistic \(T_n\) captures essentially the same information. Recall that the definition of $T_n$ and $B_i$ in \eqref{eq::definition of numerator T_n} and \eqref{eq::definition of numerator T_nA}, respectively, and note that 
%\[T_n = \frac{1}{n}\sum_2^n B_i, \qquad B_i := \frac{g_i(X_i) - g_i(Y_i)}{k_i}.\]
%Here, 
\(g_i(x)\) denotes the number of \(k_i\)-nearest neighbors of \(x\) among the previous \(i-1\) samples that come from \(X_1, \dots, X_{i-1}.\) If the total number of cross-sample edges at time \(i\) is denoted by \(C_i\), then 
\[C_i =(k_i- g_i(X_i)) + g_i(Y_i),\]
and hence \( B_i=1-\frac{C_i}{k_i}\). Thus, our accumulated nearest-neighbor score $T_n$ can also be interpreted in terms of cross-sample edges. The main difference is that the accumulation is done sequentially, rather than on the pooled sample as a whole. A further distinction arises when the neighborhood sizes $k_i$ vary with $i$. Note that the conventional cross-edge-count statistic \eqref{eq::graph based two sample statistic} assigns equal weight to each edge. In contrast, the statistic $T_n$ only assigns equal weight to the edges counted in at the individual stages of the sequential construction. For the sequentially constructed graph, the weights assigned to the edges generally differ when $k_i$ varies with $i$.

While the proposed test is similar in spirit to conventional graph-based two-sample tests, its sequential formulation introduces several important distinctions. These warrant further discussion, and constitute the main contributions of this work.

\begin{itemize}

\item \textbf{Simple calibration} : The most common way of calibrating graph-based two-sample tests is through a permutation test. By resampling the sample labels repeatedly, the exchangeability of sample labels under the null allows one to produce realizations from the permutation distribution of the test statistic \eqref{eq::graph based two sample statistic}, that are exchangeable under the null. However, calibrating through permutations of the sample labels can be computationally expensive when a large number of permutations is required. Alternatively, one may use a Gaussian approximation to the permutation distribution under suitable regularity conditions \cite{friedmanrafskytest,henze1988multivariate,bhattacharya2020detectionthresholds,kanekar2026power}. This requires traversing the graph to estimate the variance of a sum of edge-indexed indicators with dependencies induced by the structure of the underlying graph.

In contrast, our sequential construction yields the martingale
difference sequence $\{B_i\}_i$ under the null hypothesis.
Although the nearest-neighbor score functions at different stages
are constructed from overlapping historical samples, the martingale
difference property ensures that their contributions to the test
statistic are uncorrelated under the null hypothesis.
This allows us to estimate the variance directly through the
accumulated squared differences. The estimator $\sigma_n^2$ can
be computed alongside the test statistic, without any additional
nearest-neighbor searches or graph calculations.
The resulting studentized statistic is asymptotically standard
normal under the null hypothesis and suitable conditions (\Cref{theorem::asymptotic null distribution} below), providing a
simple calibration procedure. As simulations in \Cref{section::level on synthetic data}, this approximation is good even for modest sample sizes.

\item \textbf{Pooling information across graph densities} : The density of the underlying graph can have a substantial effect on the power of graph-based two-sample tests. For example, the \(k\)-nearest-neighbor and \(k\)-minimum spanning tree graphs allow the number of edges to increase with \(k\), and previous work has shown that increasing graph density can improve power considerably \cite{chen2017new,ruth2014new,kanekar2026power}. However, denser graphs are not necessarily more powerful: in the extreme case of a complete graph, the number of cross-sample edges is entirely determined by the sample sizes and contains no information about the underlying distributions. Choosing an appropriate graph density is therefore an important practical consideration, akin to choosing a tuning parameter, and the best choice may depend on the alternative under study.

Conventional graph-based tests typically construct a single graph with a specified edge density; in the case of the \(k\)-nearest-neighbor graph, exactly \(k\) neighbors are calculated for all points in the sample. While one can consider multiple densities, selecting among or combining the resulting statistics requires additional steps for calibration. Our sequential construction provides a natural way to pool information across different densities within a single statistic. In particular, the number of neighbors \(k_i\) can vary according to a prespecified sequence, allowing different stages of the test to incorporate information from different neighborhood sizes. We can then combine these contributions into one accumulated nearest-neighbor score \(T_n\), and calibrate it using the variance estimator \(\sigma_n^2\). We also prove results on the asymptotic validity and power of the test (\Cref{theorem::asymptotic null distribution,theorem::consistency of the test against fixed alternatives}) in the case where \(k_i\) is allowed to grow with \(i\), which puts the above approach on firm mathematical ground.

\item \textbf{Unequal sample sizes} : One limitation of the test formulated in \Cref{section::description of new two sample test} is its reliance on paired observations, which requires the two samples to have equal sizes. In contrast, conventional graph-based tests can be applied directly to samples of unequal sizes. Nevertheless, the paired structure is not essential to the underlying martingale construction. By reserving some observations as an initial historical sample, or by comparing batches containing unequal numbers of observations from the two groups, we can extend the proposed approach to accommodate unequal sample sizes while preserving the martingale difference property under the null hypothesis. We describe these extensions in detail in \Cref{section::unequal sample sizes}.

\item Regarding the choice of edge densities, it is useful to note that the martingale property itself is preserved under very general settings. If $h_i:\mathbb R^d \to\mathbb R$ is a measurable score function constructed from the historical observations in $\mathcal D_{i-1}$, then, provided the corresponding expectations exist, the increments $B_i=h_i(X_i)-h_i(Y_i)$ still form a martingale difference sequence under the null hypothesis. In particular, the number of nearest neighbors $k_i$ can be chosen in a data-dependent manner using the historical observations, and nearest-neighbor scores
corresponding to different neighborhood sizes can be combined at each stage of the procedure. The martingale difference property is preserved even in the above setting, and an additional set of simulations strongly indicate that the extensions of the asymptotic results in \Cref{section::theoretical and practical aspects of the tests}
hold as well (see \Cref{section::data dependent selection of neighborhood size}). However, proving these results in these more general settings is beyond the scope of the present paper.
\end{itemize}

\begin{comment}
\begin{remark} \label{rem1} \HD{I am not sure, if we should mention this?}
Unlike conventional graph-based test statistics,
the proposed statistic depends on the order in which the
observations are processed. While its distribution is invariant
under any deterministic reordering within the two samples,
its realized value generally is not. In applications where
the observations have no natural ordering, one may therefore
randomly order the observations before applying the test.
\end{remark}
\end{comment}

\section{Theoretical and practical aspects of the test}
\label{section::theoretical and practical aspects of the tests}

The focus of this section is twofold. First, we state our main theoretical results on the validity and power of the test. \Cref{theorem::asymptotic null distribution} of \Cref{section::asymptotic null distribution} gives the asymptotic distribution of the test statistic in \eqref{eq::definition of the rejection criterion}. We prove that the test is consistent in \Cref{theorem::consistency of the test against fixed alternatives} of \Cref{section::consistency against general alternatives}. We make the following assumptions while proving the theoretical results.

\begin{assumption}
    
\label{assumption::main - assumptions on distributions and densities}

The distributions \(F, G\) possess continuous Lebesgue densities \(f, g\) respectively, on \(\R^d\).
    
\end{assumption}

\begin{assumption}
    
\label{assumption::main - assumptions on number of nearest neighbors}

We assume that the number of nearest neighbors $k_i$ satisfies one of the following two conditions.
\begin{itemize}
\item \(k_i = k\) for some fixed \(k\in \N\) for all \(i\) large enough.  
\item \(k_i \to \infty\), with \(
1\leq k_i\leq2(i-1)\) and \(k_i = o(i^\gamma)\) for some \(0<\gamma<1/2.\)
\end{itemize}
\end{assumption}

The test as described in \Cref{section::description of new two sample test} is applicable only to settings where the sample sizes are equal. However, the framework is flexible enough to easily accommodate more general sample sizes. We discuss some variants of the test in \Cref{section::unequal sample sizes}.

\subsection{Asymptotic null distribution}
\label{section::asymptotic null distribution}

Recall from \Cref{section::description of new two sample test} the definition of the statistic \(T_n\) as,

\[ T_n = \frac{1}{n}\sum_{i=2}^n B_i, \qquad B_i=\frac{g_i(X_i)-g_i(Y_i)}{k_i},\]
where \(g_i(x)\) is the function providing the nearest-neighbor counts based on the historical samples. Recalling the definition of the variance estimate in \eqref{variancest} we obtain the studentized test statistic

\begin{equation}
\frac{T_n}{\sigma_n} = \dfrac{\frac{1}{n}\sum_2^n B_i}{\sqrt{\frac{1}{n^2}\sum_2^n B_i^2}} , 
\label{det1}
\end{equation}
whenever $\sigma_n>0$ and we define $\frac{T_n}{\sigma_n} =0$ otherwise. Our first main result shows the asymptotic normality of this statistic under the null hypothesis. The martingale structure of \(T_n\) described in \Cref{section::description of new two sample test} offers a simple way of deriving this using any one of a variety of Central Limit Theorems (CLTs) for martingales available in the literature. In our proof, we use the CLT for self-normalized martingales from \cite{fan2018berry}. 

\begin{theorem} \label{theorem::asymptotic null distribution}
    
Let \Cref{assumption::main - assumptions on distributions and densities,assumption::main - assumptions on number of nearest neighbors} hold true. Further, let \(f = g\) almost everywhere on \(\R^d\). Then,
\[\sup_{x\in \R} \left | \prob\left(\frac{T_n}{\sigma_n} \leq x\right) - \Phi(x)\right | \to 0,\]
as \(n \to \infty,\) where \(\Phi\) denotes the distribution function of the standard normal distribution. 
\end{theorem}

As a consequence of  \Cref{theorem::asymptotic null distribution} it follows that the decision rule \eqref{eq::definition of the rejection criterion} defines an asymptotic  level  test for the hypotheses \eqref{det0}. We prove \Cref{theorem::asymptotic null distribution} in \Cref{section::proof of validity under the null}.

\subsection{Consistency against general alternatives}
\label{section::consistency against general alternatives}

The rejection criterion in \eqref{eq::definition of the rejection criterion} is one-sided, in that it rejects the null when the statistic is large in value. This can be motivated empirically by the example of the normal location family in \Cref{fig::null and alternate initial comparison} where the accumulated nearest neighbor score \(T_n\) is seen to generally be greater under the alternate than under the null. The following result shows that the positive drift under the alternate is a more general fact, not restricted to the normal location family.

\begin{proposition}\label[proposition]{proposition::limiting value of T_n under the alternate}

Under \Cref{assumption::main - assumptions on distributions and densities,assumption::main - assumptions on number of nearest neighbors},

\[T_n \overset{p}{\to} \delta(f,g):=  \bigintssss \frac{f^2(x) - f(x)g(x)}{f(x) + g(x)} ~ dx = \frac{1}{2}\bigintssss \frac{(f(x) - g(x))^2}{f(x) + g(x)} ~ dx.
\]

\end{proposition}

The second expression above for the quantity \(\delta(f,g)\) shows that,  \(f = g\)  almost everywhere if and only if   \(\delta(f, g) = 0\) and, it is always positive otherwise. Thus, \(\delta(f,g)\) can be thought of as a divergence or distance between absolutely continuous probability distributions. \Cref{proposition::limiting value of T_n under the alternate} establishes \(\delta(f,g)\) as the limiting value of \(T_n\), which shows that \(T_n\) has a positive drift 
%under the alternate. This was already hinted at with the example of the normal location family in \Cref{fig::null and alternate initial comparison}. The above result shows that the positive drift 
in the mean holds under a wide range of alternatives as demonstrated in \Cref{fig::null and alternate initial comparison} for the the normal location family.

The divergence \(\delta(f,g)\) is closely related to the Henze--Penrose divergence, defined in \citep{henze1999multivariate} as

\[ \delta_{\text{HP}}(p,f,g) = \int_{\mathbb R^d}\frac{f(x)g(x)}{pf(x)+(1-p)g(x)}\,dx, \qquad p\in (0,1).
\]

In particular, we note that \(\delta_{\text{HP}}(1/2,f,g) = \frac{1 - \delta(f,g)}{2}.\) Previous works have shown the HP divergence to be the limiting value of the  graph-based statistic \eqref{eq::graph based two sample statistic} for multiple underlying graphs \citep{henze1999multivariate,ariascastro2015consistency,bhattacharya2020detectionthresholds}. \Cref{proposition::limiting value of T_n under the alternate} shows that the proposed test statistic \(T_n\) captures asymptotically the same 
discrepancy between the distributions as previous graph-based statistics. However, the martingale 
structure of our statistic substantially simplifies 
its calibration.

We now show the consistency of the test \eqref{eq::definition of the rejection criterion}.

\begin{theorem}\label{theorem::consistency of the test against fixed alternatives}

Let \Cref{assumption::main - assumptions on distributions and densities,assumption::main - assumptions on number of nearest neighbors} be true. Further, assume \(f\neq g\) on a set of positive measure. Then,

\[\prob\left(\frac{T_n}{\sigma_n} > z_{1-\alpha}\right) \to 1.\]
In particular, the test has limiting power $1$.
\end{theorem}

\Cref{proposition::limiting value of T_n under the alternate} and \Cref{theorem::consistency of the test against fixed alternatives} are proved in \Cref{section::proof of limiting value of T_n under the alternate}.

\subsection{Extending to unequal sample sizes}
\label{section::unequal sample sizes}

A general two-sample testing problem considers independent samples \(X_1,\ldots,X_{n_1}\) from \(F\) and \(Y_1,\ldots,Y_{n_2}\) from \(G\). In the discussion of the proposed test in \Cref{section::description of new two sample test} we assumed the data is organized into pairs \(\{(X_i,Y_i)\}_{i=1}^n\). As such, a strict interpretation of the test restricts its application to the setting where the sample sizes \(n_1\) and \(n_2\) are equal. The same discussion emphasizes however that the martingale property is preserved under more general settings. The central fact is that at each time \(i\), the observations \(X_i, Y_i\) being compared using the nearest neighbor scores \(g_i(X_i), g_i(Y_i)\) are independent of the historical sample used to construct the nearest-neighbor scores. We now describe several extensions that accommodate unequal sample sizes.

\subsubsection{Almost equal sample sizes}

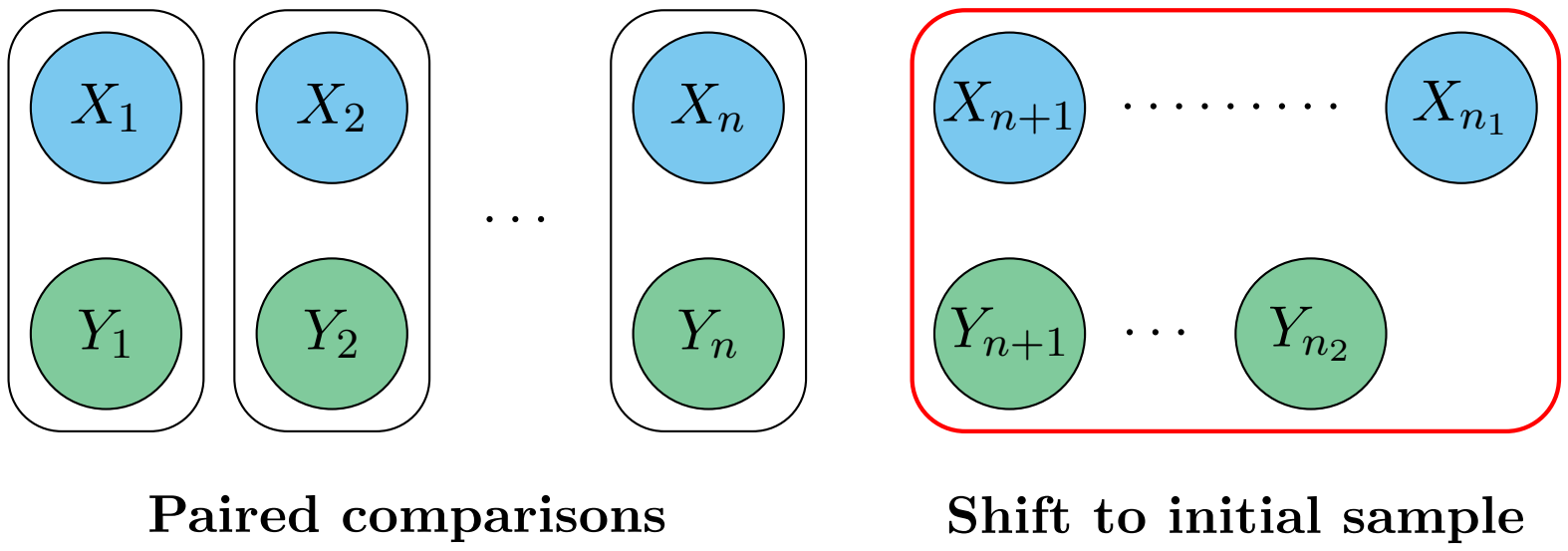
\begin{figure}[htbp]

\centering
\begin{tikzpicture}[
    xnode/.style={
        draw,
        circle,
        minimum size=10mm,
        inner sep=0pt,
        fill=Cerulean!50
    },
    ynode/.style={
        draw,
        circle,
        minimum size=10mm,
        inner sep=0pt,
        fill=Green!50
    },
    pairbox/.style={
        draw,
        rounded corners=10pt,
        inner xsep=4pt,
        inner ysep=4pt
    }
]

% First pair
\node[xnode] (x1) at (0,1.5) {$X_1$};
\node[ynode] (y1) at (0,0) {$Y_1$};
\node[pairbox, fit=(x1)(y1)] (p1) {};

% Second pair
\node[xnode] (x2) at (1.5,1.5) {$X_2$};
\node[ynode] (y2) at (1.5,0) {$Y_2$};
\node[pairbox, fit=(x2)(y2)] (p2) {};

% Ellipsis
\node at (2.75,0.75) {$\cdots$};

% Final pair
\node[xnode] (xn) at (4,1.5) {$X_n$};
\node[ynode] (yn) at (4,0) {$Y_n$};
\node[pairbox, fit=(xn)(yn)] (pn) {};

% Leftover samples
\node[xnode] (xn_p_one) at (6,1.5) {$X_{n+1}$};
\node (x_ellipsis) at (7.5,1.5) {$\cdots \cdots \cdots$};
\node[xnode] (xn_one) at (9,1.5) {$X_{n_1}$};

\node[ynode] (yn_p_one) at (6,0) {$Y_{n+1}$};
\node (y_ellipsis) at (7,0) {$\cdots$};
\node[ynode] (yn_two) at (8,0) {$Y_{n_2}$};

% Red box enclosing leftover samples
\node[
    pairbox,
    draw=red,
    thick,
    fit=(xn_p_one)(x_ellipsis)(xn_one)
        (yn_p_one)(y_ellipsis)(yn_two)
] (initial) {};

% Labels
\node[font=\small, below=8pt]
    at ($(p1.south)!0.5!(pn.south)$)
    {\textbf{Paired comparisons}};

\node[font=\small, below=8pt]
    at (initial.south)
    {\textbf{Shift to initial sample}};

\end{tikzpicture}

\caption{Illustration of almost equal sample sizes case}
\label{fig::almost equal sample sizes}
\end{figure}

Suppose that we have \(n_1\) observations from \(F\) and \(n_2\) observations from \(G\), with \(n_1>n_2\). One way obvious but unattractive way of handling this situation is to simply ignore the excess observations from the first sample. A more reasonable approach is to instead allow the practitioner to choose the number of paired comparisons. More precisely, let \(n\leq \min(n_1, n_2)\) denote the desired number of comparisons. We arrange the first \(n\) observations into pairs \((X_1,Y_1),\ldots,(X_n,Y_n)\) and use the observations \(X_{n+1},\ldots,X_{n_1}, Y_{n+1},\ldots,Y_{n_2}\) as an initial sample. The test now proceeds as before except, the nearest neighbors for each pair \(X_i, Y_i\) are now calculated after including the initial samples among the candidate points. This method is illustrated in \Cref{fig::almost equal sample sizes}, and can be formalized as follows.

\[ \Dcal_0 = \{X_{n+1},\ldots,X_{n_1},Y_{n+1},\ldots,Y_{n_2}\} \]
denote the initial sample, and redefine the historical samples by

\[ \Dcal_i = \Dcal_0 \cup \{X_1,\ldots,X_i,Y_1,\ldots,Y_i\}, \qquad 1\leq i\leq n. \]
Correspondingly, we redefine the filtration by setting

\[ \Fcal_0 = \sigma\bigl( \Dcal_0  \bigr) \]

and

\[ \Fcal_i = \sigma\bigl(\Fcal_0, X_1,\ldots,X_i, Y_1,\ldots,Y_i \bigr), \qquad 1\leq i\leq n. \]

As before, for each \(i\), we let \(g_i(x)\) denote the number of observations from the first group among the \(k_i\) nearest neighbors of \(x\) in \(\Dcal_{i-1}\). We can define the accumulated nearest neighbor scores in an identical manner as before,

\[ T_n = \frac1n\sum_{i=1}^n B_i, \qquad B_i := \frac{g_i(X_i)-g_i(Y_i)}{k_i}, \qquad 1\leq i\leq n.\]

\(T_n\) is still a sum of martingale differences, and we can define the variance estimate exactly as before,

\[\sigma_n^2 := \frac{1}{n^2}\sum_2^n B_i^2.\]

The studentized statistic is obtained as \(T_n/\sigma_n.\) This approach highlights a tradeoff between the size of the initial sample and the number of paired comparisons. A large number of comparisons is preferable since that is the way in which the test accumulates evidence against the null. However, a large initial sample allows the nearest-neighbor scores to be constructed using a richer collection of historical observations, making the comparisons more informative. With this observation, the relative sample sizes become relevant in the implementation of the test.

The maximum number of paired comparisons is \(n=n_2\). In this case, the initial sample consists entirely of the \(n_1-n_2\) excess observations from \(F\). Consequently, the initial comparisons are relatively uninformative, since the nearest-neighbor scores of both new observations are both close to \(k_i\) which makes the differences close to \(0.\) If the sample sizes \(n_1, n_2\) are similar, lowering the value of \(n\) alleviates this problem easily since this reserves observations from both groups for initialization, at the cost of very few comparisons. For substantially unbalanced samples, however, obtaining a reasonably balanced initial sample may require sacrificing a considerable number of comparisons. This motivates moving beyond the paired structure altogether. We next consider comparisons involving unequal numbers of observations from the two groups, first when their sample sizes admit an exact ratio, and subsequently in a more flexible setting where the batch sizes and number of comparisons can be chosen independently.

\subsubsection{Ratios apart from 1:1}

\label{section::ratios apart from one to one}

\begin{figure}[htbp]

\centering
\begin{tikzpicture}[
    xnode/.style={
        draw,
        circle,
        minimum size=10mm,
        inner sep=0pt,
        fill=Cerulean!50
    },
    ynode/.style={
        draw,
        circle,
        minimum size=10mm,
        inner sep=0pt,
        fill=Green!50
    },
    pairbox/.style={
        draw,
        rounded corners=10pt,
        inner xsep=4pt,
        inner ysep=4pt
    }
]

% First group

\node[xnode] (x1) at (0.7,1.5) {$X_1$};
\node[xnode] (x2) at (1.8,1.5) {$X_2$};
\node[ynode] (y1) at (0.2,0) {$Y_1$};
\node[ynode] (y2) at (1.25,0) {$Y_2$};
\node[ynode] (y3) at (2.3,0) {$Y_3$};
\node[pairbox, fit=(x1)(x2)(y1)(y2)(y3)] (p1) {};

% Second group

\node[xnode] (x3) at (4.5,1.5) {$X_3$};
\node[xnode] (x4) at (5.6,1.5) {$X_4$};
\node[ynode] (y4) at (4,0) {$Y_4$};
\node[ynode] (y5) at (5.05,0) {$Y_5$};
\node[ynode] (y6) at (6.1,0) {$Y_6$};
\node[pairbox, fit=(x3)(x4)(y4)(y5)(y6)] (p2) {};

% Ellipsis

\node at (8.05,0.75) {$\cdots$};

% Third group

\node[xnode] (x2n_m_1) at (10.5,1.5) {$X_{2n-1}$};
\node[xnode] (x2n) at (11.6,1.5) {$X_{2n}$};
\node[ynode] (y3n_m_2) at (10,0) {$Y_{3n-2}$};
\node[ynode] (y3n_m_1) at (11.05,0) {$Y_{3n-1}$};
\node[ynode] (y3n) at (12.1,0) {$Y_{3n}$};
\node[pairbox, fit=(x2n_m_1)(x2n)(y3n_m_2)(y3n_m_1)(y3n)] (p3) {};

\end{tikzpicture}

\caption{Illustration of the case where \(m_1 = 2, m_2 = 3\).}
\label{fig::unequal sample sizes}
\end{figure}
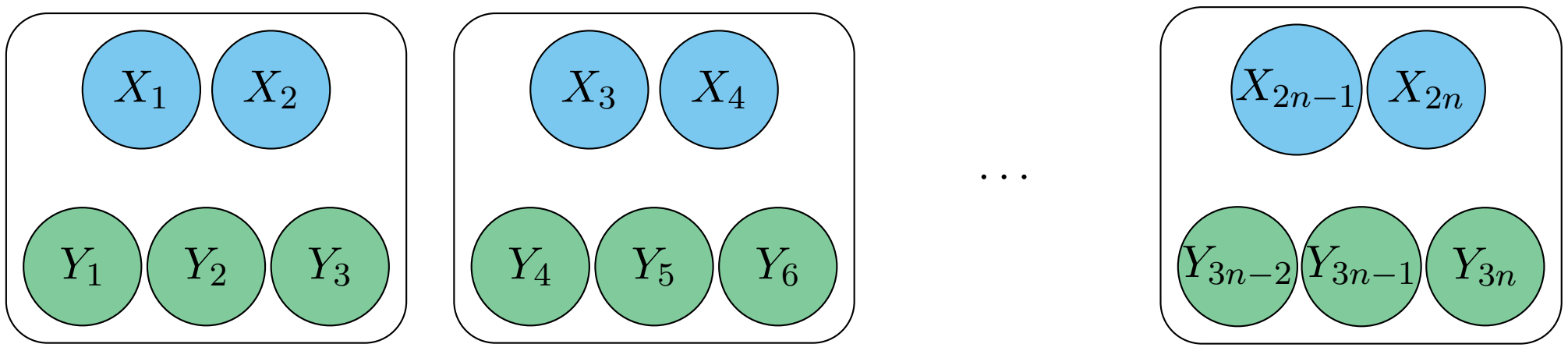

Consider a generalization of the equal sample sizes case, where the sample sizes satisfy \(n_1 = m_1 n\) and \(n_2 = m_2 n\), for some \(m_1, m_2, n \in \N\). Instead of processing observations in pairs, we process them in batches containing \(m_1\) observations from the first sample and \(m_2\) observations from the second sample. The historical samples are now given by

\[\Dcal_i = \{X_1,\ldots, X_{m_1i}, Y_1, \ldots, X_{m_2i}\}.\]
This approach is illustrated in \Cref{fig::unequal sample sizes} for $m_1=2$ and  $m_2=3$. As before, let \(g_i(x)\) denote the number of observations among the \(k_i\) nearest neighbors of \(x\) in the pooled historical sample \(\Dcal_{i-1}\) that come from the first-sample. The information obtained across time points can now be accumulated in nearly the same manner as before. We define

\[
B_i=
\frac{1}{k_i m_1}\sum_{j=1}^{m_1}
g_i\bigl(X_{m_1(i-1)+j}\bigr)
-
\frac{1}{k_i m_2}\sum_{j=1}^{m_2}
g_i\bigl(Y_{m_2(i-1)+j}\bigr)
,
\qquad i=2,\ldots,n,
\]
such that, each \(B_i\) compares the average nearest-neighbor scores of the two batches. Under the null hypothesis, the two averages have the same conditional expectation, and hence the sequence \(\{B_i\}_{i=2}^n\) continues to form a martingale difference sequence. The accumulated nearest neighbor score \(T_n\), and the variance estimate \(\sigma_n^2\) can still be defined in terms of the \(B_i\)'s, and we can construct a self-normalized test statistic in exactly the same manner as before. 

\begin{comment}
\HD{We might add a result what $T_n$ is estimating in this case. I {\bf guess:}
$$
\delta_\pi(f,g)
=
\int_{\mathbb R^d}
\frac{\pi f(x)\{f(x)-g(x)\}}
{\pi f(x)+(1-\pi)g(x)}\,dx =
\pi(1-\pi)
\int_{\mathbb R^d}
\frac{\{f(x)-g(x)\}^2}
{\pi f(x)+(1-\pi)g(x)}\,dx,
$$
where $\pi = m_1/(m_1+m_2)$ .}
\end{comment}

\subsubsection{General sample sizes}

The preceding two approaches can be generalized to accommodate arbitrary sample sizes \(n_1\) and \(n_2\). Rather than requiring the sample sizes to be in an exact ratio, we allow the practitioner to choose positive integers \(m_1,m_2\), representing the number of observations from each group used in a comparison, along with the total number of comparisons \(n\). The only mathematical requirement is that \(n_i > m_in\) for \(i=1, 2\), to ensure enough samples to carry out the desired comparisons. Having chosen \(m_1m m_2, n\) we can now form \(n\) groups of samples, each with \(m_1\) samples from the first group and \(m_2\) from the second by randomly sampling without replacement. The remaining observations are then reserved as an initial sample, and the test proceeds as in the previous constructions. We consider the finite sample distribution of the test statistic under the more general settings described in this section, in \Cref{section::level on synthetic data}.

\section{Numerical experiments}

\subsection{Approximation of the asymptotic null distribution}
\label{section::level on synthetic data}

\begin{figure}[htbp]
\centering
\includegraphics[width=0.24\linewidth]{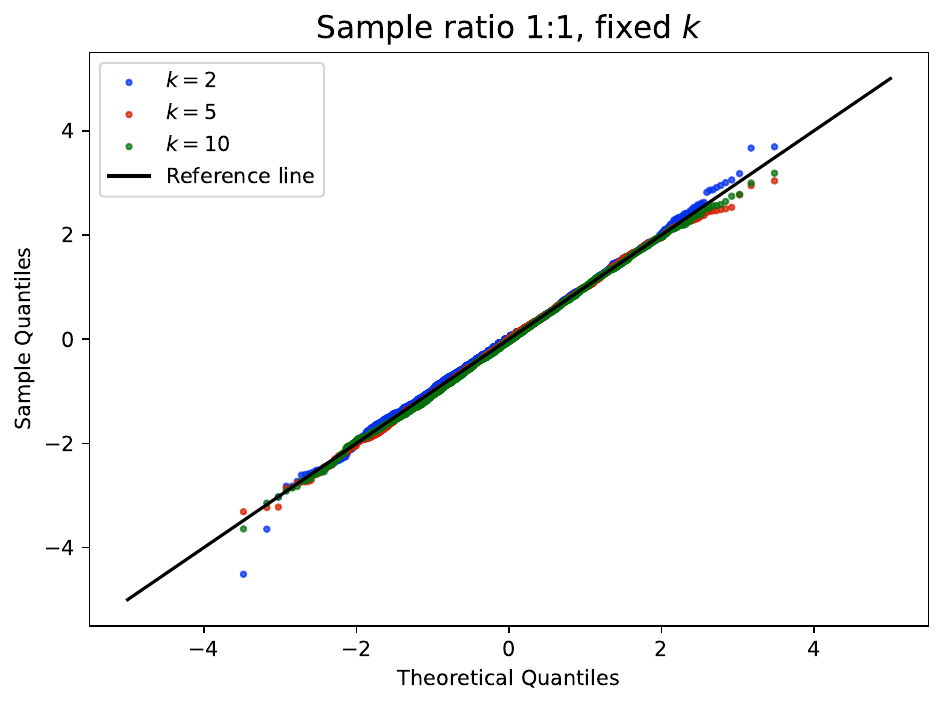}
\includegraphics[width=0.24\linewidth]{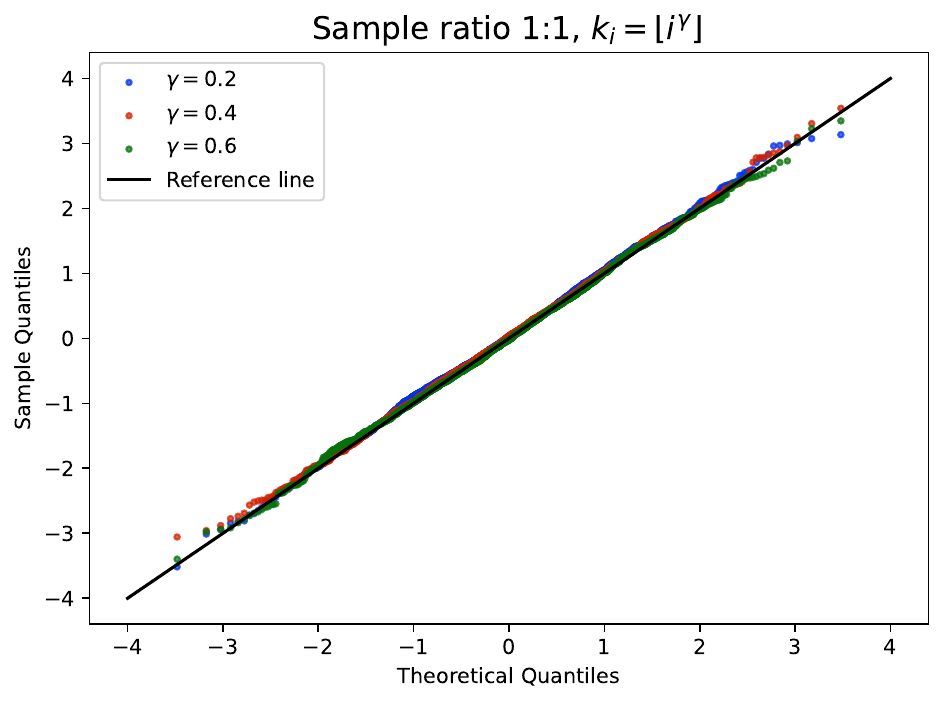}
\includegraphics[width=0.24\linewidth]{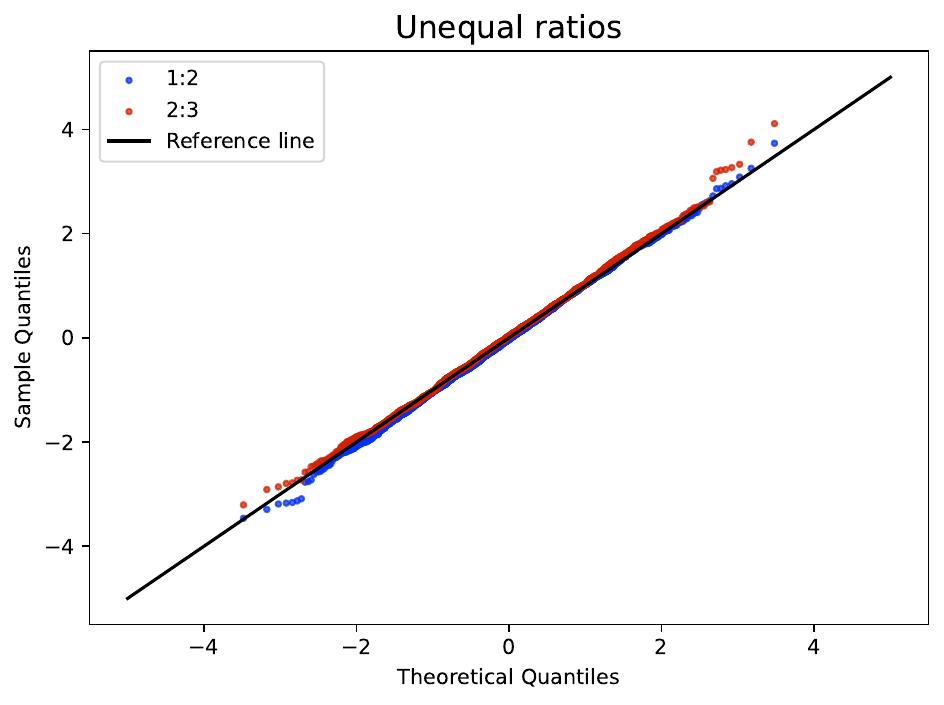}
\includegraphics[width=0.24\linewidth]{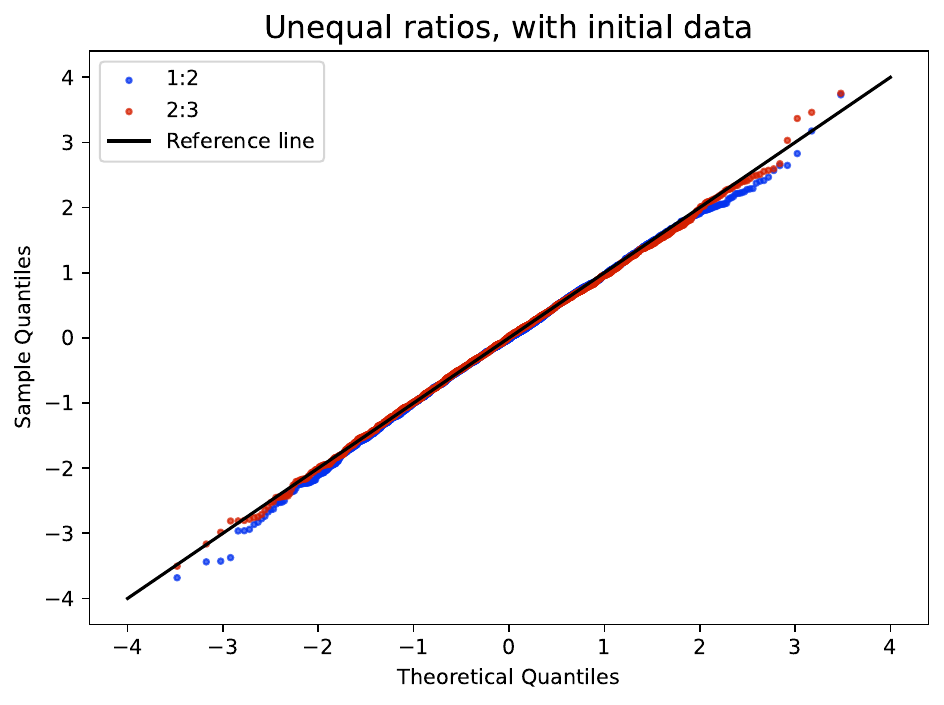}
\caption{Empirical null distribution of the martingale nearest-neighbor statistic with \(\normal(0, I_{10})\) data. From left to right, the panels contain the plots for equal sample sizes and fixed \(k_i\), equal sample sizes and growing \(k_i\), unequal sample ratios (ratios different from 1:1), and unequal sample ratios with initial data.}
\label{fig::QQ plots Gaussian}
\end{figure}

In this section, we investigate the asymptotic normal approximation of the studentized statistic in finite samples. We look at four settings:

\begin{itemize}
\item Equal sample sizes, with \(k_i = k\) fixed for all \(i\). In our experiments, we take 200 observations in each sample and \(k=2, 5, 10.\)
\item Equal sample sizes with \(k_i\) growing with \(i\). We consider \(k_i = \lfloor i^\gamma \rfloor\) with \(\gamma \in \{0.2,0.4,0.6\}\). The sample size is again \(200\) per sample.
\item Sample size ratios apart from 1:1. We consider the case of unequal sample sizes as described in \Cref{section::ratios apart from one to one}, with sample size ratios of \(1:2\) and \(2:3\). By considering 200 total comparisons, we get sample sizes of \((200,400)\) and \((400,600)\), respectively. In both cases, we allow \(k_i\) to grow as well with \(k_i = \lfloor i^\gamma \rfloor\) for \(\gamma = 0.3\).
\item Unequal ratios with initial data. In the most general setting, we can treat some of the data as an initial sample on which to compute nearest-neighbors, and process the remaining samples in given batch sizes. For this setting, we take 20 observations from each sample as initial data keeping other hyperparameters the same as in the third case.
\end{itemize}

The limiting standard normal distribution of the test statistic for equal sample sizes was established in \Cref{theorem::asymptotic null distribution}. This case is covered by the first two settings described above. Along with the equal sample sizes case, we also described ways to adapt the testing procedure to more general sample sizes in \Cref{section::unequal sample sizes}. These are covered in the third and fourth settings.

Throughout, the two samples are generated independently from the \(\normal(0,I_{10})\) distribution, and we perform 2000 Monte Carlo replications for each setting. For each of the four settings, we construct Q--Q plots comparing the empirical quantiles of the studentized test statistic with those of the standard normal distribution. The simulation results are presented in \Cref{fig::QQ plots Gaussian}. These illustrate that normal approximation persists across different choices of neighborhood sizes, sample size ratios and initialization schemes.  

\subsection{Power comparison on synthetic data}
\label{section::power on synthetic data}

In this section, we carry out a numerical study of the empirical power of the proposed martingale \(k\)-nearest-neighbor two-sample test on synthetic data. In the power study, we consider the two-sample test defined in \eqref{eq::definition of the rejection criterion} as well as the variants given in \Cref{section::unequal sample sizes} for unequal sample sizes, and those which use part of the sample as initial data. The power study covers two settings --- the normal location family, and a comparison between the normal and Student's \(t\)-distributions. Empirical power is estimated as the proportion of rejections across 100 independent trials, with the test being carried out at the level \(\alpha = 0.05\).

An important objective is to compare the performance of the martingale nearest-neighbor tests with other graph-based tests. For this, we include the graph-based two-sample tests that use the \(k\)-nearest-neighbor test \cite{henze1988multivariate} and the minimum spanning tree test \cite{friedmanrafskytest}, in the study. The test statistic used for this is the one defined in \eqref{eq::graph based two sample statistic} with a permutation test used for calibration.

\subsubsection{Normal location family}
\label{section::power in normal location family}

\begin{figure}[htbp]
\centering
\includegraphics[width = \linewidth]{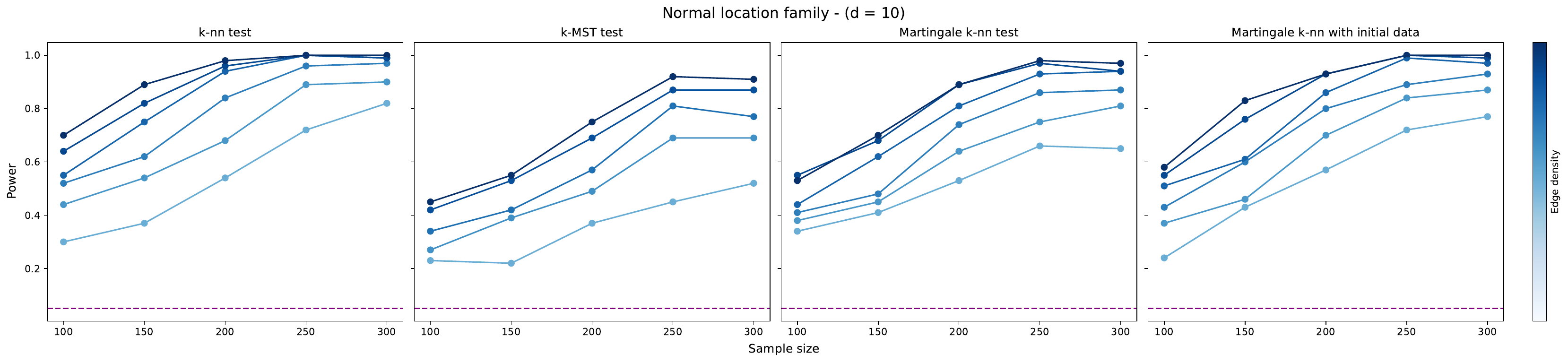}
\caption{Power simulations results in the normal location family of the \(k\)-nearest-neighbor test \cite{henze1988multivariate} and the minimum spanning tree test \cite{friedmanrafskytest}, the martingale nearest-neighbors test (two leftmost panels), and the martingale nearest-neighbors tests proposed in this paper (two rightmost panels). Different curves in each panel correspond to different edge densities. The purple dotted line represents the level \(\alpha = 0.05.\)}

\label{fig::normal location family power}
\end{figure}

We consider the empirical power of the martingale nearest-neighbor test in the normal location family in \(d = 10\) dimensions. The two-sample problem takes $F = \normal(0,I_{10})$ and $G = \normal(h,I_{10})$, where $h = (0.3,\ldots,0.3,0,\ldots,0)^\top$, with the first five coordinates equal to $0.3$ and the remaining five equal to zero. The sample sizes of both groups are taken to be equal. We compare the power of the proposed test with the nearest-neighbor test, and the \(k\)-MST-based Friedman--Rafsky test. We also investigate the variant of the proposed test using initial data as described in \Cref{section::unequal sample sizes}, in which $20\%$ of the observations from each sample are used to initialize the historical sample.

\Cref{fig::normal location family power} displays the results of this simulation, with the sample size plotted on the \(X\)-axis and the power on the \(Y\)-axis. To investigate the effect of edge density on power, we vary certain hyperparameters for each test. This yields multiple power curves in each panel of \Cref{fig::normal location family power} for each test. The edge density is varied as follows, for each of the tests:
\begin{itemize}
\item For the conventional $k$-nearest-neighbor test (leftmost panel of \Cref{fig::normal location family power}), we take the number of neighbors to be $k_n = \lceil n^\gamma\rceil$. Here \(n\) denotes the sample size, and the exponent \(\gamma\) lies in \([0,1]\). In our experiments, we used equally spaced values of \(\gamma\) in \(\{0.25, 0.35, \ldots, 0.75\}\). The edge density hyperparameter for this test is the exponent \(\gamma\), which is represented by the shade of blue used in the power plots. The shade of blue darkens as the value of \(\gamma\) increases from 0.25 to 0.75.
\item The results of the martingale two-sample test, and its variant incorporating an initial sample are plotted in the two rightmost panels of \Cref{fig::normal location family power}. For these tests, we need to specify the number of nearest-neighbors
\(k_i\) used at each step \(i\). Here \(i\) denotes the size of the historical sample used for the nearest-neighbor computation. We use \( k_i = \lfloor i^\gamma \rfloor\), with the same choices of \(\gamma\) as for the nearest-neighbor test. Same as for the conventional nearest-neighbor test, the density hyperparameter is once again the exponent \(\gamma\) which is represented by the shade of blue used for the power curve. A darker shade of blue indicates a higher value of \(\gamma\). For the variant of the martingale test with initial data, we use 20\% of the total data as initial data.

\item The simulation results with the \(k\)-MST test are plotted in the second panel of \Cref{fig::normal location family power}. The \(k\)-MST is constructed by combining multiple spanning trees. The \(1\)-MST is the spanning tree with the minimal sum of pairwise distances on the edges included in the tree. Having constructed the \(1\)-MST, we can now consider the tree with the minimal sum of pairwise distances, among spanning trees created from edges not included in the \(1\)-MST. The \(2\)-MST is constructed by taking the union of this tree with the \(1\)-MST. By repeating this process, we obtain the generalized \(k\)-MST. For the two-sample test based on this graph, the edge density is naturally represented by the value of \(k\). We consider $k$-MST graphs with $k=1,\ldots,5$, with the shade of blue darkening as the value of \(k\) increases.
\end{itemize}

From \Cref{fig::normal location family power} we see that the martingale nearest-neighbor tests are comparable in power to the other two graph-based tests.

\subsubsection{Normal versus t-distribution}
\label{section::power for normal versus tdistribution}

\begin{figure}[htbp]
\centering
\includegraphics[width = \linewidth]{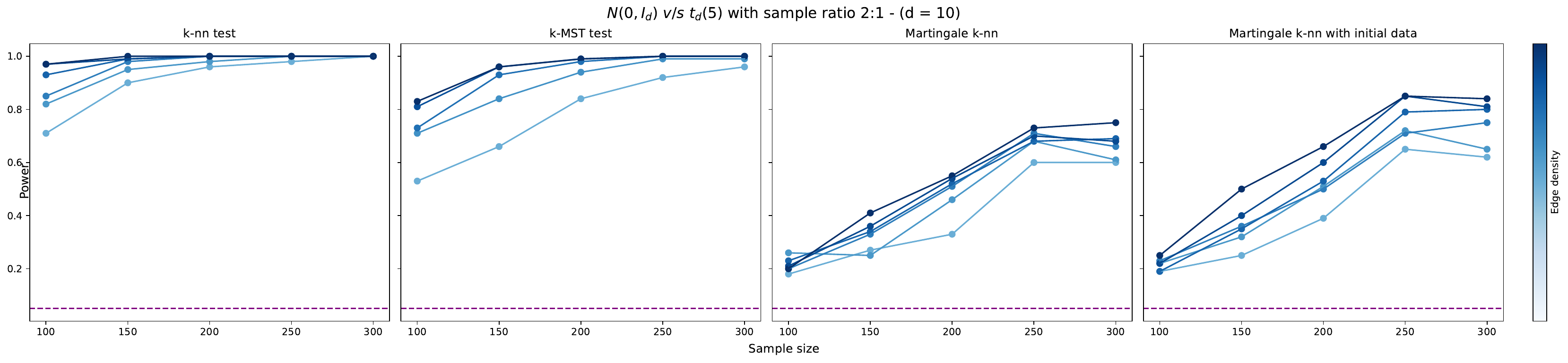}
\includegraphics[width = \linewidth]{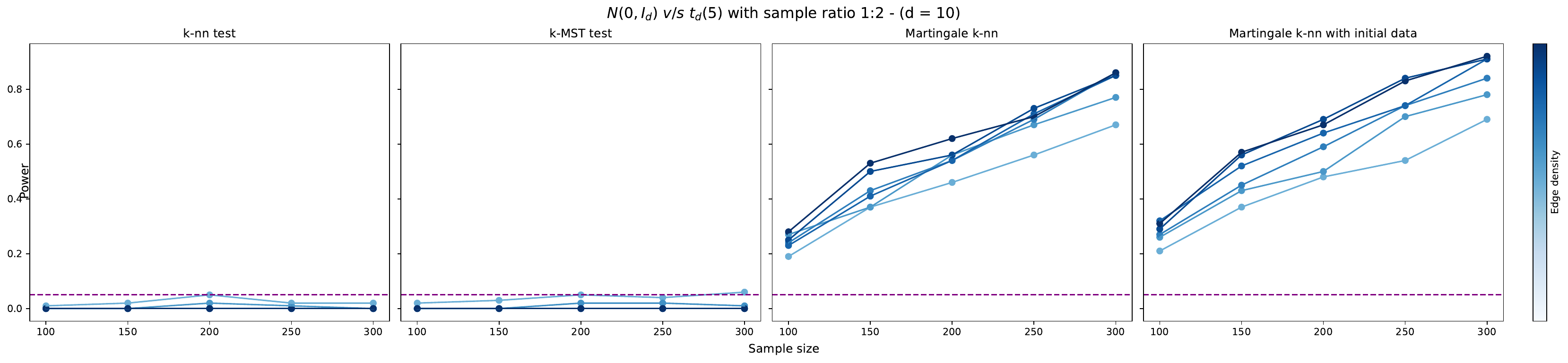}
\caption{Power comparison across different graph based tests in the case of \(\normal(0,I_{10} ) \versus t_{10} (5)\). The upper panels contains results for the sample ratio being 2:1 and the bottom panel for the sample ratio 1:2. The shade of each power curve represents the edge density. The purple dotted line denotes the level \(\alpha = 0.05.\)}
\label{fig::normal versus t-dist}
\end{figure}

In the second example, we consider the performance of four tests in distinguishing between the standard normal and \(t\)-distributions. The ambient is the same, with $F = \normal(0,I_{10})$ and $G = t_{10}(5)$, where the latter denotes the distribution of a random vector
with ten independent standard $t$-distributed coordinates with
five degrees of freedom. In this experiment, we investigate the
performance of the proposed test under unequal sample sizes. The upper panel of \Cref{fig::normal versus t-dist} plots the power of the four tests when the sample sizes from the standard normal and the \(t\)-distribution are in the ratio 2:1 and the lower panel does the same for the sample ratio 1:2. The color of the power curves denotes the edge density as in the normal location experiment.

The power comparisons in this example are more interesting. When the ratio of the sample sizes from the normal and $t$-distributions is 2:1, the conventional nearest-neighbor and MST-based tests exhibit high power, generally outperforming the martingale-based tests. However, reversing the sample size ratio leads to a dramatic deterioration in the power of both conventional tests, with their power dropping from nearly one to nearly zero. In contrast, the power of the martingale-based tests remains relatively undisturbed.

Such polarization in the power of graph-based two-sample tests, where simply interchanging the sample sizes of the two distributions can lead to drastically different power behavior, has been documented in previous works \citep{chen2017new,bhattacharya2020detectionthresholds,kanekar2026power}. These works point out empirically and theoretically that this effect can be especially pronounced in scale families. This observation is relevant to the current example since the standard normal and \(t\)-distributions both have mean zero, but the \(t\)-distribution has heavier tails and an inflated variance. \cite{chen2017new,kanekar2026power} propose variants of the MST and nearest-neighbor tests that alleviate such issues in the power. Our experiments suggest that the martingale-based approaches could be an alternate way of achieving the same goal.

\subsection{A real data experiment}
\label{section::real data experiment}

We investigate the performance of the proposed test on the Condition Monitoring of Hydraulic Systems dataset from the UCI Machine Learning Repository\footnote{\hyperlink{1}{https://archive.ics.uci.edu/dataset/447/condition+monitoring+of+hydraulic+systems}}. The dataset consists of 2,205 rows, each representing an operating cycle of an experimental hydraulic system. Every cycle lasts 60 seconds, during which measurements from 17 sensor channels are recorded at different sampling frequencies. This results in a total of 43,680 sensor measurements per cycle. Along with this, the dataset also contains information on the operating condition of four components of the hydraulic system in each cycle: the cooler, the hydraulic valve, the internal pump, and the hydraulic accumulator. The operating conditions of each component can take 2 to 4 different values which represent a range of conditions from optimal functioning to varying degrees of degradation. The status of each operating system is represented by a categorical variable.

We first reduce the dimensionality of the data by a factor of ten by averaging consecutive blocks of ten measurements within each sensor channel, resulting in a 4,368-dimensional representation of each operating cycle. Next, we perform principal component analysis and retain the first ten principal components, which together explain approximately 96\% of the total variance.

The two-sample testing problems are constructed by partitioning the observations according to the operating condition of a particular component. For instance, the hydraulic valve has four operating conditions, represented by values of 100, 90, 80 and 73, corresponding to optimal functioning, small switching lag, severe switching lag and near-total failure, respectively. By selecting observations corresponding to valve conditions of 100 and 90, irrespective of the operating conditions of the other components, we obtain two groups whose underlying distributions may differ as a consequence of differences in the operating condition of the valve. We construct analogous testing problems based on the operating conditions of the hydraulic accumulator and the cooler.

To investigate the performance of the proposed test under varying degrees of departure from the null hypothesis, let \(\widehat F\) and \(\widehat G\) denote the empirical distributions corresponding to two such operating conditions. We construct two samples, with the first sample drawn entirely from \(\widehat F\) and the second constructed by drawing a proportion \(p\) of the observations from \(\widehat G\) and the remaining proportion \((1-p)\) observations from \(\widehat F\). The two-sample problem is thus

\[ {\widehat F}~~ \versus ~~p\cdot {\widehat G} + (1-p) \cdot {\widehat F}, \qquad p \in (0,1).\]

\begin{figure}[htbp]
    \centering
    \includegraphics[width=0.9\linewidth]{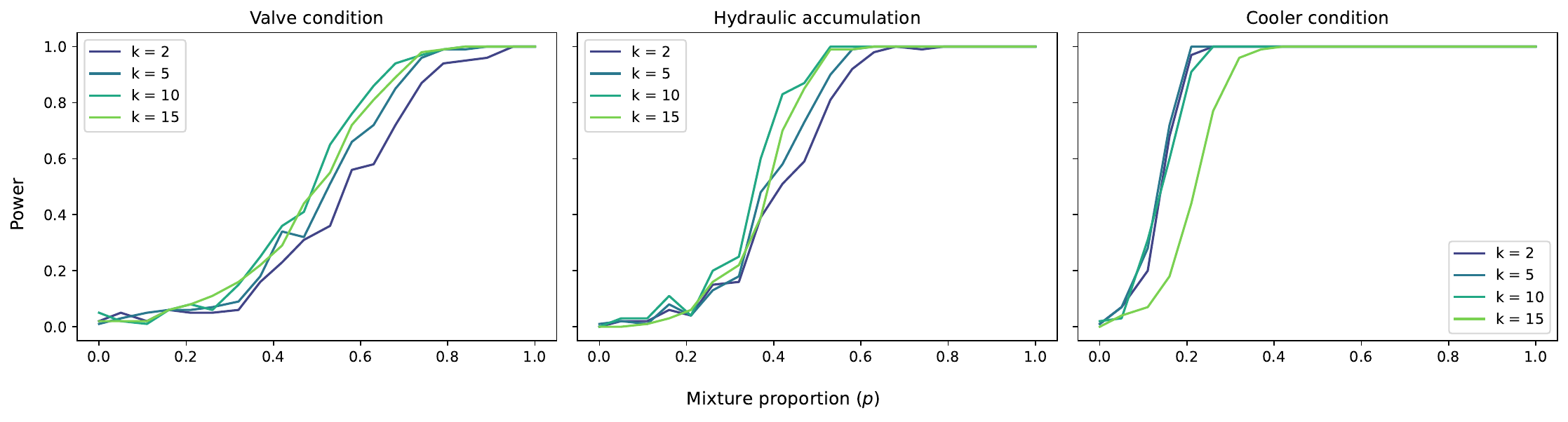}
    \caption{Power of the martingale \(k\)-nearest-neighbors test on the hydraulic sensor dataset.}
    \label{fig::real data power}
\end{figure}

Varying \(p\) thus allows us to interpolate between two distinct operating conditions. The sample size of both groups is 75. We repeat the sampling procedure 100 times for a range of values \(p\) and report the empirical rejection frequencies. We implement the proposed test with fixed neighborhood sizes \(k = 2, 5, 10, 15\). The results are plotted in \Cref{fig::real data power}.

\section{Future directions}

\label{section::future directions}

We briefly outline two possible direction for future research. These arise by considering the nearest-neighbor score function \(g_i\) in two different ways.

\subsection{Extensions to other graph-based tests}

As emphasized in the paper, the nearest-neighbors method used in constructing the function \(g_i\) makes the proposed test closely related to the class of graph-based two-sample tests. A natural direction for future work is to investigate whether the martingale approach can be extended to other underlying graphs. A particularly useful feature of the nearest-neighbor construction is its inherently pointwise nature --- one only needs to know the distance of all points from a given point to calculate its nearest neighbors. This allows us to construct the score function $g_i$ using only the preceding observations and to evaluate it separately at $X_i$ and $Y_i$.

Extending this approach to tests based on graphs such as minimum spanning trees and optimal bipartite matchings appears to be considerably more challenging. Unlike the nearest-neighbor construction, these graphs are characterized by global optimization criteria. The introduction of a new observation can alter the graph structure among the preceding observations themselves. This makes it difficult to associate a score function which depends only on past observations. Given an arbitrary graph functional, for instance the minimal spanning tree, it would be interesting to develop analogs which can be constructed in a sequential manner. Combining this with the martingale difference approach would give rise to a general class of two-sample tests which preserves the essential features of the original graph-based tests but is in addition provides a simple calibration method. 

\subsection{Sequential estimation of discriminating functions}

An alternate viewpoint is to instead consider the functions \(\{g_i\}_i\) as sequential estimates of an objective function. It is not difficult to show that for a given \(x,\) the function \(g_i\) approaches the function
\[
    \eta(x):=\frac{f(x)}{f(x)+g(x)}.
\]

 It is easy to see that for \(X, Y\) distributed as \(F, G\) respectively, and \(\Bcal =  \eta (X) -  \eta  (Y)\) we have  

\[\E(\Bcal) = \delta(f,g), \]

where \(\delta(f,g)\) is the limiting quantity defined in \Cref{proposition::limiting value of T_n under the alternate}.  Indeed, this is an important ingredient of the proof of \Cref{proposition::limiting value of T_n under the alternate}. The functions \(g_i\) serve as finite sample estimates of the function \(\eta\), and accordingly the differences \(B_i\) do the same for \(\Bcal\).

More generally, one could consider estimating a function \(\Tilde{\eta}\), a particular choice of a discriminator between two distributions. The martingale difference structure continues to hold if we use any suitably integrable estimate \(\widehat{g}_{i-1}\) constructed using only the preceding observations. This is of particular interest in the case where \(\Tilde{\eta}\) is a witness function for an integral probability metrics of the form
\[
    d_{\mathcal H}(F,G)
    :=
    \sup_{h\in\mathcal H}
    \left|\int h\,dF-\int h\,dG\right|,
\]
where \(\mathcal H\) is a suitable class of functions. This idea has been explored before in the context of kernel Maximum Mean Discrepancy (MMD) two-sample tests \citep{chatterjee2025martingale}. In this setting, \(\Hcal\) is taken to be the unit ball of the Reproducing Kernel Hilbert Space (RKHS) associated with a suitable kernel, and the authors use sequential estimates of the kernel MMD witness function to construct an asymptotically standard normal two-sample statistic. A natural direction for future work is to investigate the class of tests that use sequentially updated estimates of the witness function, for a given class of functions \(\Hcal\). An appealing feature of this framework is that it offers a route to combining modern machine learning methods for function estimation with the simple calibration procedure provided by the underlying martingale structure. From a theoretical standpoint, it would be particularly interesting to understand how the complexity of the function class influences the power of the resulting tests.

\bigskip 

\noindent
{\bf Acknowledgements} This work has been partially supported by the Deutsche Forschungsgemeinschaft (DFG): TRR 391 {\it Spatio-temporal Statistics for the Transition of Energy and Transport} (520388526); Research Unit 5381 \textit{Mathematical Statistics in the Information Age} (460867398).

\bibliographystyle{plainnat}
\bibliography{bibliography}

\clearpage

\appendix

\startcontents[appendix]

\begin{center}
    {\LARGE \bfseries Appendix}
\end{center}

\printcontents[appendix]{}{1}[3]{}

\vspace{1em}

The appendix is largely dedicated to the proofs of the theoretical results in the paper --- \Cref{theorem::asymptotic null distribution}, \Cref{proposition::limiting value of T_n under the alternate}, \Cref{theorem::consistency of the test against fixed alternatives}, and the necessary technical results. The validity of the test is given by \Cref{theorem::asymptotic null distribution} which is proved in \Cref{section::proof of validity under the null}. The consistency of the test is a consequence of the \Cref{theorem::consistency of the test against fixed alternatives}, which in turn follows from \Cref{proposition::limiting value of T_n under the alternate}. Both of these results are proved in \Cref{section::proof of limiting value of T_n under the alternate}. The auxillary results required in the proofs are given in \Cref{section::technical results}. We include a short discussion on an additional variant of the test in \Cref{section::data dependent selection of neighborhood size}.

\section{Notation and assumptions}

\label[appendix]{section::recall of notation and assumption}

We begin by recalling some notation, and the assumptions required for the proofs. Throughout this section, we assume that the data consist of
independent and identically distributed pairs
\((X_1,Y_1),\ldots,(X_n,Y_n)\) drawn from \(F\otimes G\),
where \(F\) and \(G\) are distributions on \(\R^d\).
For notational convenience, we write \(X_{1:i}\) to denote
the collection \(X_1,\ldots,X_i\), and adopt the same convention
for other indexed collections. We define the filtration
\[
    \Fcal_i := \sigma(X_{1:i},Y_{1:i}),
\]
representing the information available after observing the
first \(i\) pairs of observations. The proposed two-sample test is constructed by computing nearest neighbors sequentially as each new pair of observations is introduced. We denote the prespecified sequence of neighborhood sizes by \(\{k_i\}_{i\geq 2}\), where \(1\leq k_i\leq 2(i-1)\). Throughout our theoretical analysis, we make the following assumptions on the distributions \(F,G\) and the sequence \(\{k_i\}_{i\geq 2}\).

\begin{tcolorbox}
\begin{assumption}
\label{assumption::assumptions of distributions and densities}
The distributions \(F\) and \(G\) possess densities \(f\) and \(g\),
respectively, which are continuous on their respective domains.
\end{assumption}
\end{tcolorbox}

\begin{tcolorbox}
\begin{assumption}
\label{assumption::assumptions on number of nearest neighbors}
The sequence of neighborhood sizes \(\{k_i\}_{i\geq 2}\)
satisfies one of the following two conditions:
\begin{itemize}
    \item \(k_i=k\) for all \(i\) large enough, for some fixed
    positive integer \(k\);
    \item \(k_i\to\infty\) with \(1\leq k_i \leq 2(i-1)\), and \(k_i=o(i^\gamma)\) for some \(0<\gamma<1/2.\)
\end{itemize}
\end{assumption}
\end{tcolorbox}

Recall the definition of the test statistic. For each \(i\geq 2\), let \(g_i\) be the random function that counts the number of observations from \(X_{1:i-1}\) among the \(k_i\)-nearest neighbors of a point \(x\) in the pooled historical sample \((X_{1:i-1},Y_{1:i-1})\). Put formally,
\begin{align*}
g_i(x)
:= \sum_{j=1}^{i-1}
\indicator\Bigg\{
    &\sum_{\substack{1\leq l\leq i-1\\l\neq j}}
    \indicator\{\|X_j-x\|>\|X_l-x\|\}\\
    &+\sum_{l=1}^{i-1}
    \indicator\{\|X_j-x\|>\|Y_l-x\|\}
    < k_i
\Bigg\}.
\end{align*}
Under \Cref{assumption::assumptions of distributions and densities},
distance ties occur with probability zero for the query points
\(X_i\) and \(Y_i\). The difference in neighborhood counts of the observations \(X_i\) and \(Y_i\) as
\[
    D_i := g_i(X_i)-g_i(Y_i).
\]
The proposed two-sample statistic is then given by
\begin{equation}
\label{eq::definition of the martingale statistic}
    T_n := \frac{1}{n}\sum_{i=2}^n\frac{D_i}{k_i},
\end{equation}
and the corresponding variance estimator is
\begin{equation}
\label{eq::definition of the variance estimate}
    \sigma_n^2 :=
    \frac{1}{n^2}\sum_{i=2}^n\frac{D_i^2}{k_i^2}.
\end{equation}
The resulting studentized test statistic is \(T_n/\sigma_n\).

\section{Proof of \Cref{theorem::asymptotic null distribution}}

\label[appendix]{section::proof of validity under the null}

In this section, we prove \Cref{theorem::asymptotic null distribution} which states that under the null \(H_0 : f=g\) and \Cref{assumption::assumptions of distributions and densities,assumption::assumptions on number of nearest neighbors},

\[\sup_{x\in \R}\left|\prob\left(\frac{T_n}{\sigma_n}\leq x\right) - \Phi(x)\right| \to 0.\]

The proof uses the martingale CLT of \cite{fan2018berry}. Under \(H_0\), we have
\[\E(D_i\mid \Fcal_{i-1})=0,\]

so that $\{D_i/k_i\}_{i\geq 2}$ is a martingale difference sequence and the corresponding partial-sum process is an $\Fcal_i$-adapted martingale. Thus, the ratio \(T_n/\sigma_n\) is a self-normalized martingale and its limiting distribution can be identified under appropriate conditions using the aforementioned martingale CLT.

Denote
\begin{align}
&s_i^2 = \frac{\E(D_i^2)}{k_i^2}, \label{eq::definition of second moment of single difference}\\
&J_n = \sum_{i=2}^n s_i^2. \label{eq::definition of sum of second moments of the differences}
\end{align}

Using the martingale CLT of \cite{fan2018berry} with $p=2$, it is sufficient to prove

\begin{tcolorbox}

\begin{align}
\frac{1}{J_n^2}\sum_{i=2}^n \frac{\E(D_i^4)}{k_i^4} &\to 0, \label{eq::sum of the fourth moments under the null}\\
\frac{1}{J_n}\sum_{i=2}^n \frac{\Var(D_i\mid \Fcal_{i-1})}{k_i^2}-1
&=
\frac{1}{J_n}\sum_{i=2}^n \frac{\E(D_i^2\mid \Fcal_{i-1})}{k_i^2}-1
\to 0 \text{ in $L^2$}. \label{eq::convergence of conditional variances under the null}
\end{align}
\end{tcolorbox}

The two limits in \Cref{eq::sum of the fourth moments under the null,eq::convergence of conditional variances under the null} are proved in \Cref{section::sum of the fourth moments under the null,section::convergence of conditional variances under the null}. Before proceeding to the proofs, we define one quantity that will be crucial to our calculations under the null hypothesis.

The sigma algebra \(\Fcal_i\) contains the information in the data observed upto time \(i\). Since the data comes from two groups, \(\Fcal_i\) implicitly captures two types of information --- the locations of the points and which group they belong to. Under the null hypothesis \(F=G\), the sampling of the locations and the assignment of group labels can be viewed as two independent steps.

More precisely, we may first sample \(Z_1,\ldots,Z_{2i}\) i.i.d. from the common distribution \(F\), and then independently sample a label vector \((L_1,\ldots,L_{2i})\) uniformly from the set of all label vectors containing exactly \(i\) labels of each type. The indices with to the label \(1\) constitute the sample \(X_{1:i}\), while those with the label \(2\) constitute the sample \(Y_{1:i}\). We define \(\Fcal'_i\) as
\[\Fcal_i' := \sigma\left(Z_1, \ldots, Z_{2i}\right).\]
This is the sigma-algebra containing solely the information about the locations of the points, not their group labels. Indeed, under the null the group membership is independent of \(\Fcal_i'\). In our proofs under the null, we will need to condition on \(\Fcal_i'\). In some sense, this is analogous to conditioning on the order statistics of a univariate sample.

\subsection{Bounding the sum of the fourth moments}

\label[appendix]{section::sum of the fourth moments under the null}

\begin{tcolorbox}

In this section, we will prove the statement in \eqref{eq::sum of the fourth moments under the null},

\[\frac{1}{J_n^2}\sum_{i=2}^n \frac{\E(D_i^4)}{k_i^4} \to 0,\]

under \(H_0.\)
\end{tcolorbox}

To bound the sum of the fourth moments, we first show that, for all sufficiently large $i$, there exists a constant $C>0$ such that
$$s_i^2\geq Ck_i^{-1}.$$
This gives
$$J_n\geq C\sum_{i=2}^n k_i^{-1}$$
up to an irrelevant finite number of initial terms. To lower bound \(s_i^2,\) let $A_i$ denote the event that $X_i,Y_i$ have a common $k_i$-nearest neighbor among $X_{1:i-1},Y_{1:i-1}$. We can upper bound \(\prob(A_i)\) by taking a union over all points in the collection \(X_{1:{i-1}}, Y_{1:i-1}\) and considering the probability of each being a common \(k_i\)-nearest neighbor of \(X_i, Y_i\). These individual probabilities are a special case of the probability considered in \Cref{lemma::set-common-nearest-neighbor}. The resulting union bound gives
$$\prob(A_i)\leq C\frac{k_i^2}{i}$$
for some constant $C$ independent of $i$. Recall that \(\Fcal'_i\) denotes the sigma algebra consisting of only the locations of the points \(X_{1:i},Y_{1:i}\). Conditioned on \(\Fcal'_i\), the only randomness in the collection \(X_{1:i},Y_{1:i}\) is the labels of each points, and under this conditioning the labels are exchangeable.

Notice that on $A_i^c$, the two $k_i$-nearest-neighbor sets of $X_i$ and $Y_i$ are disjoint. Therefore, conditional on $\Fcal'_{i-1},X_i,Y_i$ and on $A_i^c$, the pair $g_i(X_i),g_i(Y_i)$ has the same distribution as the numbers of red balls obtained in two successive draws of size $k_i$ without replacement from a box containing $i-1$ red and $i-1$ blue balls. The moments of the pair \(g_i(X_i), g_i(Y_i)\) conditioned on the above are simple to calculate. In particular,
\begin{align*}
\E(D_i^2\indicator_{A_i^c}\mid \Fcal'_{i-1},X_i,Y_i)
&=
\frac{(i-1)k_i}{2(i-1)-1}\indicator_{A_i^c}.
\end{align*}

Taking expectations,
$$\E(D_i^2)
\geq
\frac{(i-1)k_i}{2(i-1)-1}\prob(A_i^c).$$
Under \Cref{assumption::assumptions on number of nearest neighbors}, $k_i^2/i\to 0$. Hence $\prob(A_i^c)\to 1$, and therefore, for all sufficiently large $i$,
$$s_i^2=\frac{\E(D_i^2)}{k_i^2}\geq Ck_i^{-1}.$$

It remains to verify \eqref{eq::sum of the fourth moments under the null}. Since $|D_i|\leq k_i$,
$$\frac{1}{J_n^2}\sum_{i=2}^n\frac{\E(D_i^4)}{k_i^4}
\leq \frac{n}{J_n^2}.$$
If $k_i=k$, then $J_n\geq Cn$ for some $C>0$ and the right hand side is $O(n^{-1})$. If $k_i \asymp \lfloor i^\gamma\rfloor$, then
$$J_n\geq C\sum_{i=2}^n i^{-\gamma}\asymp n^{1-\gamma}$$
and hence
$$\frac{n}{J_n^2}=O(n^{2\gamma-1})\to 0$$
for $\gamma<1/2$. This proves \eqref{eq::sum of the fourth moments under the null}.

\subsection{Concentration of conditional variance}

\label[appendix]{section::convergence of conditional variances under the null}

In this section, we will prove the $L^2$ convergence in \eqref{eq::convergence of conditional variances under the null}. Since
$$J_n=\sum_{i=2}^n s_i^2,$$
we have
\begin{align*}
\left(\frac{1}{J_n}\sum_{i=2}^n\frac{\Var(D_i\mid\Fcal_{i-1})}{k_i^2}-1\right)^2
&=
\frac{1}{J_n^2}
\left(
\sum_{i=2}^n
\left\{
\frac{\E(D_i^2\mid\Fcal_{i-1})}{k_i^2}-s_i^2
\right\}
\right)^2\\
&\leq
\frac{n}{J_n^2}
\sum_{i=2}^n
\left(
\frac{\E(D_i^2\mid\Fcal_{i-1})}{k_i^2}-s_i^2
\right)^2.
\end{align*}
Hence
\begin{align*}
\E\left[
\left(\frac{1}{J_n}\sum_{i=2}^n\frac{\Var(D_i\mid\Fcal_{i-1})}{k_i^2}-1\right)^2
\right]
&\leq
\frac{n}{J_n^2}
\sum_{i=2}^n
\frac{\Var(V_i)}{k_i^4},
\end{align*}
where
$$V_i:=\E(D_i^2\mid\Fcal_{i-1})=\Var(D_i\mid\Fcal_{i-1}).$$
Thus, it is enough to obtain suitable bounds on the individual variances $\Var(V_i)$. We will use the Efron--Stein inequality for this purpose. Since the index $i$ is fixed for the foreseeable future, we drop it from some of the notation where convenient.

For $r<i$, let $(X_r',Y_r')$ denote a pair independent of $\Fcal_i$ having the same distribution as $(X_1,Y_1)$. Let $\Hcal_r$ denote the sigma algebra generated by $\Fcal_{i-1}$ and $(X_r',Y_r')$. Let $g_i^{(r)}$ be the nearest-neighbor partition function induced by the collection
$$(X_1,Y_1),\dots,(X_r',Y_r'),\dots,(X_{i-1},Y_{i-1}).$$
Then
\begin{align*}
D_i^{(r)} &= g_i^{(r)}(X_i)-g_i^{(r)}(Y_i),\\
V_i^{(r)} &= \Var(D_i^{(r)}\mid\Hcal_r)
= \E((g_i^{(r)}(X_i)-g_i^{(r)}(Y_i))^2\mid\Hcal_r).
\end{align*}
Further, since $(X_r',Y_r')$ is independent of the original sample,
$$V_i=\E(D_i^2\mid\Hcal_r).$$
Thus $V_i$ and $V_i^{(r)}$ are the original and replacement versions of the same function of the labelled pairs $(X,Y)_{1:i-1}$. We will apply the Efron--Stein inequality to these quantities.

Since $V_i$ is a symmetric function of the i.i.d labelled pairs
$(X_1,Y_1),\dots,(X_{i-1},Y_{i-1})$, the Efron--Stein inequality and symmetry give
\begin{align*}
\Var(V_i)
&\leq
\frac{1}{2}\sum_{r=1}^{i-1}
\E\left[(V_i-V_i^{(r)})^2\right]\\
&=
\frac{i-1}{2}
\E\left[(V_i-V_i^{(1)})^2\right].
\end{align*}

We now bound the final expectation. Recall that
$$
V_i=\E(D_i^2\mid\Hcal_i),
\qquad
V_i^{(1)}=\E((D_i^{(1)})^2\mid\Hcal_i).
$$
Therefore,
\begin{align*}
|V_i-V_i^{(1)}|
&\leq
\E\left(
|D_i^2-(D_i^{(1)})^2|
\mid\Hcal_i
\right)\\
&=
\E\left(
|D_i-D_i^{(1)}|
|D_i+D_i^{(1)}|
\mid\Hcal_i
\right).
\end{align*}
Since $|D_i|,|D_i^{(1)}|\leq k_i$,
\begin{align*}
|V_i-V_i^{(1)}|
&\leq
2k_i
\E\left(
|D_i-D_i^{(1)}|
\mid\Hcal_i
\right)\\
&\leq
2k_i
\E\left(
|g_i(X_i)-g_i^{(1)}(X_i)|
+
|g_i(Y_i)-g_i^{(1)}(Y_i)|
\mid\Hcal_i
\right).
\end{align*}
Under $H_0$, $X_i$ and $Y_i$ have the same distribution and are independent of $\Hcal_i$. Thus,
$$
|V_i-V_i^{(1)}|
\leq
4k_i
\E\left(
|g_i(X_i)-g_i^{(1)}(X_i)|
\mid\Hcal_i
\right).
$$

Let
$$
\Delta_i(x):=
|g_i(x)-g_i^{(1)}(x)|.
$$
Let $X_i'$ be an independent copy of $X_i$, independent of $\Hcal_i$. Conditional on $\Hcal_i$, $X_i$ and $X_i'$ are i.i.d, and hence
\begin{align*}
(V_i-V_i^{(1)})^2
&\leq
16k_i^2
\left(
\E(\Delta_i(X_i)\mid\Hcal_i)
\right)^2\\
&=
16k_i^2
\E\left(
\Delta_i(X_i)\Delta_i(X_i')
\mid\Hcal_i
\right).
\end{align*}
Taking expectations,
\begin{equation*}
\E\left[(V_i-V_i^{(1)})^2\right]
\leq
16k_i^2
\E\left[
\Delta_i(X_i)\Delta_i(X_i')
\right].
\end{equation*}

Define the event
\begin{align*}
\Bcal_i(x)
:=
&\left\{
\text{$X_1$ or $Y_1$ is among the $k_i$-nearest neighbors of $x$
in the original sample}
\right\}\\
&\qquad\cup
\left\{
\text{$X_1'$ or $Y_1'$ is among the $k_i$-nearest neighbors of $x$
in the replacement sample}
\right\}.
\end{align*}
If $\Bcal_i(x)$ does not occur, replacing $(X_1,Y_1)$ by $(X_1',Y_1')$
does not change the $k_i$-nearest-neighbor set of $x$. Moreover, replacing
one pair can change at most two positions in this set. Therefore,
$$
\Delta_i(x)\leq 2\indicator\{\Bcal_i(x)\}.
$$
It follows that
\begin{align*}
\E\left[(V_i-V_i^{(1)})^2\right]
&\leq
64k_i^2
\prob\left(
\Bcal_i(X_i)\cap \Bcal_i(X_i')
\right).
\end{align*}

We will now upper bound the probability of the intersection above. Let
\[
S_1:=\{X_1,Y_1,X_1',Y_1'\}.
\]
Consider the augmented collection consisting of
\[
X_{2:i-1},Y_{2:i-1},X_1,Y_1,X_1',Y_1',X_i,X_i'.
\]
Under $H_0$, all of these points are i.i.d. If $\Bcal_i(X_i)$ occurs, then
some point of $S_1$ is among the $(k_i+3)$-nearest neighbors of $X_i$
in this augmented collection, and the same logic applies to $X_i'$. Thus, the event \(\Bcal_i(X_i)\cap \Bcal_i(X_i')\) is contained in the event that the two points \(X_i, X_i'\) have a common \((k_i+3)\)-nearest-neighbor in the set \(S_1\), when we consider the \((k_i+3)\)-nearest-neighbors computed on the augmented set stated above. This is precisely the event considered in \Cref{lemma::set-common-nearest-neighbor}, and using this lemma
\begin{align*}
\prob\left(
\Bcal_i(X_i)\cap \Bcal_i(X_i')
\right)
&\leq
C\frac{(k_i+3)^2}{i^2}\\
&\leq
C\frac{k_i^2}{i^2}.
\end{align*}

This shows,
$$
\E\left[(V_i-V_i^{(1)})^2\right]
\leq
C\frac{k_i^4}{i^2},
$$
and the Efron--Stein inequality gives
\begin{equation}
\Var(V_i)
\leq
C\frac{k_i^4}{i}.
\label{eq::variance bound for conditional variance}
\end{equation}

We can now return to \eqref{eq::convergence of conditional variances under the null}. Using
\eqref{eq::variance bound for conditional variance},
\begin{align*}
\E\left[
\left(
\frac{1}{J_n}
\sum_{i=2}^n
\frac{\Var(D_i\mid\Fcal_{i-1})}{k_i^2}
-1
\right)^2
\right]
&\leq
\frac{n}{J_n^2}
\sum_{i=2}^n
\frac{\Var(V_i)}{k_i^4}\\
&\leq
C\frac{n}{J_n^2}
\sum_{i=2}^n\frac{1}{i}\\
&\leq
C\frac{n\log n}{J_n^2}.
\end{align*}

If $k_i=k$, then $J_n\geq Cn$, and therefore
$$
\frac{n\log n}{J_n^2}
=
O\left(\frac{\log n}{n}\right)
\to 0.
$$
If $k_i=\lfloor i^\gamma\rfloor$, then $J_n\geq Cn^{1-\gamma}$, and hence
$$
\frac{n\log n}{J_n^2}
=
O\left(n^{2\gamma-1}\log n\right)
\to 0
$$
for $\gamma<1/2$. This proves
\eqref{eq::convergence of conditional variances under the null}.

\section{Proof of \Cref{proposition::limiting value of T_n under the alternate} and \Cref{theorem::consistency of the test against fixed alternatives}}

\label[appendix]{section::proof of limiting value of T_n under the alternate}

The goal of this section is to prove \Cref{proposition::limiting value of T_n under the alternate} and \Cref{theorem::consistency of the test against fixed alternatives}. We first prove \Cref{theorem::consistency of the test against fixed alternatives} assuming \Cref{proposition::limiting value of T_n under the alternate} since this proof is almost immediate.

\begin{proof}[Proof of \Cref{theorem::consistency of the test against fixed alternatives}] Since $|B_i|\leq 1$, we have
\[
\sigma_n^2
=\frac{1}{n^2}\sum_{i=2}^n B_i^2
\leq\frac{1}{n}.
\]
Moreover, by \Cref{proposition::limiting value of T_n under the alternate},
\[
T_n\xrightarrow{p}\delta(f,g)>0
\]
under the alternative hypothesis. For \(n\) large enough, we have \(\sqrt{n}\delta(f,g)/2 > z_{1-\alpha}\) and hence
\[
\mathbb P\left(
\frac{T_n}{\sigma_n}
\geq \frac{\sqrt n}{2}\delta(f,g) > z_{1-\alpha}
\right)\longrightarrow 1.
\]

This establishes the assertion.
\end{proof}

The rest of this appendix will focus on proving \Cref{proposition::limiting value of T_n under the alternate}. In addition to \Cref{assumption::assumptions of distributions and densities,assumption::assumptions on number of nearest neighbors}, we impose the following condition on the densities \(f, g\) under the alternate.

\begin{tcolorbox}
\begin{assumption}

\label{assumption::assumption on the densities under the alternative}

Under the alternate hypothesis \(H_1\), the two densities \(f, g\) of the distributions \(F, G\) differ on a set of positive Lebesgue measure.

\end{assumption}
\end{tcolorbox}

We will continue with the notation of the previous section, and also introduce some new notation.
\begin{equation}
\begin{aligned}
B_i &= \frac{D_i}{k_i}, \\
\mu_i &= \E(B_i\mid \Fcal_{i-1}),\\
w_i^2 &= \E((B_i-\mu_i)^2),\\
W_n &= \sum_{i=2}^n w_i^2.
\end{aligned}
\label{eq:new notation for proof under alternate}
\end{equation}

Under the alternate, \(T_n\) is no longer a martingale since the conditional mean \(\mu_i\) is no longer guaranteed to be 0. Instead, we can decompose \(T_n\) as follows.

\[T_n = \frac{1}{n}\sum_2^n (B_i - \mu_i) + \frac{1}{n}\sum_2^n \mu_i.\]

The sum of the conditional means can be thought of as the mean drift induced by the alternate. To derive the asymptotics of \(T_n\), we will require the following result.

\begin{lemma}[The asymptotic mean drift]\label{lemma::convergence of sum of conditional means under alternate}

Under \Cref{assumption::assumptions of distributions and densities,assumption::assumptions on number of nearest neighbors,assumption::assumption on the densities under the alternative} we have

\[\frac{1}{n}\sum_2^n \mu_i \to \bigintssss \frac{f^2(x) - f(x)g(x)}{f(x) + g(x)} ~ dx =: \delta(f,g)\]

in \(L^2\).
\end{lemma}

\Cref{lemma::convergence of sum of conditional means under alternate} is proved in \Cref{section::convergence of sum of conditional means}. We now prove \Cref{proposition::limiting value of T_n under the alternate} assuming \Cref{lemma::convergence of sum of conditional means under alternate}.

\begin{proof}[Proof of \Cref{proposition::limiting value of T_n under the alternate}]

Observe that \(\{B_i-\mu_i\}_2^n\) is a sequance of martingale differences with respect to the filtration \(\{\Fcal_i\}_1^n.\) Further, \(|B_i|, |\mu_i| \leq 1\). Hence,

\begin{align*}
\E\left(\left(\frac{1}{n} \sum_2^n (B_i - \mu_i) \right)^2\right) &= \frac{1}{n^2} \sum_2^n \E\left((B_i - \mu_i)^2\right)\\
& \leq \frac{4(n-1)}{n^2} \to 0.
\end{align*}

Thus, \(\frac{1}{n}\sum_2^n (B_i - \mu_i) \to 0\) in \(L^2\). Further, using \Cref{lemma::convergence of sum of conditional means under alternate} and Slutsky's theorem, \Cref{proposition::limiting value of T_n under the alternate} follows.

\end{proof}

\subsection{Proof of \Cref{lemma::convergence of sum of conditional means under alternate}}\label{section::convergence of sum of conditional means}

\begin{tcolorbox}
In this section we want to prove \Cref{lemma::convergence of sum of conditional means under alternate} which states that 
\[\frac{1}{n}\sum_2^n \mu_i \to \bigintssss \frac{f^2(x) - f(x)g(x)}{f(x) + g(x)} ~ dx,\]

in \(L^2\).
\end{tcolorbox}

It is sufficient to prove the following two statements:

\begin{align*}
&\E(\mu_n) \to \bigintssss \frac{f^2(x) - f(x)g(x)}{f(x) + g(x)}~dx,\\
&\Var\left(\frac{1}{n}\sum_2^n \mu_i\right) \to 0.
\end{align*}

We prove these statements in \Cref{section::convergence of sum of means to limiting value under alternate,section::concentration of sum of conditional means} respectively.

\subsubsection{Convergence of mean to limiting value}

\label[appendix]{section::convergence of sum of means to limiting value under alternate}

\begin{tcolorbox}

In this section we wish to prove
\[\E(\mu_n) \to \bigintssss \frac{f^2(x) - f(x)g(x)}{f(x) + g(x)} ~ dx,\]

as \(n\to \infty.\)
\end{tcolorbox}

We take the integrands in the following limiting expressions to be zero wherever both densities vanish.

We now show that, under the alternative, the individual means satisfy
\[
    \E[B_n]
    \longrightarrow
    \delta(f,g)
    :=
    \int_{\R^d}
    \frac{f^2(x)-f(x)g(x)}
         {f(x)+g(x)}
    \,dx.
\]

Since
\[
    \E[\mu_n]=\E[B_n],
\]
this also identifies the limiting mean of \(\mu_n\). In particular, this implies
\[
    \E[T_n]
    =
    \frac1n\sum_{i=2}^n\E[B_i]
    \longrightarrow
    \delta(f,g) = \bigintssss \frac{f^2(x) - f(x)g(x)}{f(x) + g(x)} ~ dx.
\]

Recall
\[
    B_n=B_{n,1}-B_{n,2},
\]
where \(B_{n,1}\) is the proportion of the \(k_n\)-NN's
of \(X_n\) that belong to the \(X\)-sample, while \(B_{n,2}\) is the
corresponding proportion for \(Y_n\). Define similarly
\[
    \mu_{n,1}
    :=
    \E[B_{n,1}\mid\Fcal_{n-1}],
    \qquad
    \mu_{n,2}
    :=
    \E[B_{n,2}\mid\Fcal_{n-1}],
\]
so that
\[
    \mu_n=\mu_{n,1}-\mu_{n,2}.
\]
We will show that
\[
    \E[B_{n,1}]
    =
    \E[\mu_{n,1}]
    \longrightarrow
    \int_{\R^d}
    \frac{f^2(x)}{f(x)+g(x)}
    \,dx,
\]
and, analogously,
\[
    \E[B_{n,2}]
    =
    \E[\mu_{n,2}]
    \longrightarrow
    \int_{\R^d}
    \frac{f(x)g(x)}{f(x)+g(x)}
    \,dx.
\]
We prove only the first statement, as the proof of the second is
essentially identical.

Conditioning on \(X_n=x\), we have
\[
    \E[B_{n,1}]
    =
    \int_{\R^d}
    f(x)\,
    \E[B_{n,1}\mid X_n=x]
    \,dx.
\]
Since \(0\leq B_{n,1}\leq1\), by the DCT it suffices to prove, for \(F\)-almost every \(x\),
\begin{equation}
    \E[B_{n,1}\mid X_n=x]
    \longrightarrow
    \frac{f(x)}{f(x)+g(x)}.
    \label{eq:conditional-Bn1-limit}
\end{equation}

Fix such an \(x\) with \(f(x)>0\) at which \(f\) and \(g\) are continuous. Since \(f(x)>0\) for \(F\)-almost every \(x\), it suffices to consider such points. By exchangeability,
\begin{align}
    \E[B_{n,1}\mid X_n=x]
    &=
    \frac{n-1}{k_n}
    \int_{\R^d}
    f(y)\,H_n(x,y)\,dy,
    \label{eq:Bn1-exchangeability}
\end{align}
where,
\[
    r:=\|x-y\|,
\]
and
\[
    H_n(x,y)
    :=
    \prob\left(
        Z_{n,f}(r)+Z_{n,g}(r)
        \leq k_n-1
    \right),
\]
which, for the fixed \(x\), we will also denote by \(H_n(r)\), with independent random variables
\begin{align*}
    Z_{n,f}(r)
    &\sim
    \bin\left(
        n-2,\,
        F(B(x,r))
    \right)\\
    Z_{n,g}(r)
    &\sim
    \bin\left(
        n-1,\,
        G(B(x,r))
    \right).
\end{align*}

We first restrict the range of the integral in \eqref{eq:Bn1-exchangeability} by showing that the probability \(H_n(x,y)\) is exponentially small when \(y\) is far enough from \(x\). To do this, we will show that once \(r\) is large enough, there is enough mass from \(F\) itself in the ball \(B(x,r)\) to ensure that \(B(x,r)\) contains at least \(k_n\) points from the distribution \(F\) with high probability. Thus, the probability of any point from either distribution that is further away being one of the \(k_n\)-nearest-neighbors is small. Let
\[
    R_n
    :=
    \left(
        \frac{k_n\log^m n}{n}
    \right)^{1/d}.
\]

Here, \(m>1\) is fixed. In both regimes under consideration, \(R_n\to0\). By continuity of \(f\) at \(x\) and since \(f(x)>0\), there exists \(c_x>0\) such that, for all sufficiently large \(n\),
\[
    F(B(x,r))\geq c_xr^d,\qquad 0<r\leq R_n.
\]
Hence, for all such \(r\), the mean of the binomial random variable \(Z_{n,f}(r)\) is bounded below by \(c_x(n-2)r^d\). Using \Cref{lemma::binomial bound}, we get that there exist constants \(C_0,c>0\) and \(C\geq1\), depending on \(x\) but not on \(n\), such that, for all sufficiently large \(n\),
\begin{equation}
    H_n(r)
    \leq
    \prob(Z_{n,f}(r)\leq k_n-1)
    \leq
    C\exp\{-cnr^d\},
    \qquad
    C_0k_n\leq nr^d,\quad r\leq R_n.
    \label{eq:conditional-mean-binomial-bound}
\end{equation}

Taking \(C_0\) large enough, the condition \(nr^d\geq C_0k_n\) ensures that the mean of \(Z_{n,f}(r)\) is at least \(2k_n\). In particular, at \(r=R_n\), we have \(nR_n^d=k_n\log^m n\), so the above bound applies. Since \(H_n(r)\) is non-increasing in \(r\), we get that for all \(r>R_n\),
\[
    H_n(r)
    \leq H_n(R_n)
    \leq
    C\exp\{-c k_n\log^m n\}.
\]

Altogether, this implies
\[
    \frac{n-1}{k_n}
    \int_{B(x,R_n)^c}
    f(y)H_n(\|x-y\|)\,dy
    \leq \frac{C(n-1)}{k_n}\exp\{-ck_n\log^m n\}
    \longrightarrow0.
\]

Thus it remains to study
\begin{equation}
    \frac{n-1}{k_n}
    \int_{B(x,R_n)}
    f(y)H_n(\|x-y\|)\,dy.
    \label{eq:conditional-mean-inner-ball}
\end{equation}

Using spherical coordinates centered at \(x\), define
\[
    \widetilde f_x(r)
    :=
    r^{d-1}
    \int_{\mathbb S^{d-1}}
    f(x+r\theta)\,d\sigma(\theta).
\]
Then \eqref{eq:conditional-mean-inner-ball} becomes
\begin{equation}
    \frac{n-1}{k_n}
    \int_0^{R_n}
    H_n(r)\widetilde f_x(r)\,dr.
    \label{eq:conditional-mean-radial}
\end{equation}

We now treat the two regimes of fixed and growing \(k_n\) separately.

\paragraph{The case of asymptotically constant \(k_n\).}

For this part of the proof, we assume \(k_n\equiv k\) for all large enough \(n\). Making the change of variables
\[
    r=\left(\frac{u}{n}\right)^{1/d},
\]

\eqref{eq:conditional-mean-radial} may be written as
\begin{align}
    \frac{n-1}{kd n}
    \int_0^{nR_n^d}
    &H_n\left((u/n)^{1/d}\right)
    \notag\\
    &\times
    \left[
        \int_{\mathbb S^{d-1}}
        f\left(
            x+(u/n)^{1/d}\theta
        \right)
        d\sigma(\theta)
    \right]du.
    \label{eq:fixed-k-rescaled}
\end{align}

The coefficient outside the integral converges to a constant. To show the convergence of the integral itself, we will use the DCT. By continuity of \(f\),
\begin{equation}
    \widetilde f_x(r)
    =
    dV_df(x)r^{d-1}(1+o(1))
    \qquad\text{as }r\downarrow0.
    \label{eq:f-tilde-local}
\end{equation}

Hence, we get
\begin{equation}
    \int_{\mathbb S^{d-1}}
        f\left(
            x+(u/n)^{1/d}\theta
        \right)
        d\sigma(\theta) \to f(x)\int_{S^{d-1}} d\sigma(\theta) = df(x)V_d,
    \label{eq:fixed-k-f-tilde-scaled-limit}
\end{equation}

where \(V_d\) is the volume of the \(d\)-dimensional unit ball. This convergence is uniform over \(0\leq u\leq nR_n^d\) since \(R_n\to0\). Further, by the continuity of \(f\) and \(g\), we get for each fixed \(u>0\)

\[
    nF\left(
        B\left(x,(u/n)^{1/d}\right)
    \right)
    \longrightarrow
    V_df(x)u
\]
and
\[
    nG\left(
        B\left(x,(u/n)^{1/d}\right)
    \right)
    \longrightarrow
    V_dg(x)u.
\]
Hence
\[
    Z_{n,f}\left((u/n)^{1/d}\right)
    +
    Z_{n,g}\left((u/n)^{1/d}\right)
    \Rightarrow
    \operatorname{Pois}
    \left(
        V_d(f(x)+g(x))u
    \right).
\]
Therefore,
\begin{equation}
    H_n\left((u/n)^{1/d}\right)
    \longrightarrow
    \prob\left(
        \operatorname{Pois}(\lambda_xu)
        \leq k-1
    \right),
    \qquad
    \lambda_x:=V_d(f(x)+g(x)).
    \label{eq:fixed-k-H-limit}
\end{equation}

Thus, provided the DCT can be applied to \eqref{eq:fixed-k-rescaled}, using \eqref{eq:fixed-k-H-limit}, \eqref{eq:fixed-k-f-tilde-scaled-limit} gives
\begin{align*}
    &\frac{n-1}{kd n}
    \int_0^{nR_n^d}H_n\left((u/n)^{1/d}\right)\times
    \left[
        \int_{\mathbb S^{d-1}}
        f\left(
            x+(u/n)^{1/d}\theta
        \right)
        d\sigma(\theta)
    \right]du\\
    &\to \frac{df(x)V_d}{kd}\int_0^\infty \prob(\pois(\lambda_x u)\leq k-1)~du\\
    &= \frac{V_df(x)}{\lambda_x} = \frac{f(x)}{f(x)+g(x)}.
\end{align*}
Here, we used that

\[\int_0^\infty \prob(\pois(\lambda_xu)\leq k-1)\,du=k/\lambda_x\].

Thus, we have proved the required convergence assuming the DCT can be applied. In order to apply the DCT, we can observe the following. Since \(R_n\to 0\) when \(k_n\) is fixed, we have by continuity of \(f\) that for some constant \(C>0,\)

\begin{equation}
    \sup_{u\in[0,nR_n^d],\,\theta\in\mathbb S^{d-1}}
    f(x+(u/n)^{1/d}\theta) \leq C,
    \label{eq:fixed-k-f-bound-local}
\end{equation}

for all sufficiently large \(n\). Thus, to obtain an integrable bound for the integrand in \eqref{eq:fixed-k-rescaled}, it suffices to bound \(H_n((u/n)^{1/d})\).

Using \eqref{eq:conditional-mean-binomial-bound} with \(r=(u/n)^{1/d}\) and \(k_n=k\), we obtain
\[
    H_n\left((u/n)^{1/d}\right)
    \leq
    C\indicator\{u\leq C_0k\}
    +
    Ce^{-cu}\indicator\{u>C_0k\},
\]
for \(0\leq u\leq nR_n^d\). Since \(k\) is fixed and \(nR_n^d=k\log^m n\to\infty\), extending the integrand in \eqref{eq:fixed-k-rescaled} by zero outside the range of integration justifies the use of the DCT.

\paragraph{The case of growing \(k_n\).}

Suppose now that \(k_n \to \infty\) with
\[
    k_n = o(n^\gamma),
    \qquad 0<\gamma<\frac12.
\]
In this case, making the change of variables
\[
    r=\left(\frac{uk_n}{n}\right)^{1/d},
    \qquad
    0\leq u\leq \log^m n,
\]
we can rewrite the integral in \eqref{eq:conditional-mean-radial} as
\begin{align}
    \frac{n-1}{dn}
    \int_0^{\log^m n}
    &H_n\left(
        (uk_n/n)^{1/d}
    \right)
    \notag\\
    &\times
    \left[
        \int_{\mathbb S^{d-1}}
        f\left(
            x+(uk_n/n)^{1/d}\theta
        \right)
        d\sigma(\theta)
    \right]du.
    \label{eq:growing-k-rescaled}
\end{align}

As in the case of constant \(k_n\), by continuity of \(f\) at \(x\) and since \(R_n\to0\), the integral over the sphere is uniformly bounded by a constant and converges to \(dV_df(x)\) for each fixed \(u\). In order to apply the DCT to \eqref{eq:growing-k-rescaled}, it therefore suffices to obtain an integrable bound on \(H_n((uk_n/n)^{1/d})\) which does not depend on \(n\).

Using \eqref{eq:conditional-mean-binomial-bound} with \(r=(uk_n/n)^{1/d}\), we have, for \(C_0\leq u\leq\log^m n\),
\[
    H_n\left((uk_n/n)^{1/d}\right)
    \leq Ce^{-ck_nu}
    \leq Ce^{-cu}.
\]
Thus, for all \(0\leq u\leq\log^m n\), we get
\[
    H_n\left((uk_n/n)^{1/d}\right)
    \leq
    C\indicator\{u\leq C_0\}
    +
    Ce^{-cu}\indicator\{u>C_0\}.
\]
Since the right-hand side is integrable over \([0,\infty)\) and \(\log^m n\to\infty\), we can apply the DCT after extending the integrand in \eqref{eq:growing-k-rescaled} by zero outside \([0,\log^m n]\).

It therefore remains to study the pointwise limit of \(H_n((uk_n/n)^{1/d})\). For each fixed \(u\geq0\), let
\[
    N_n(u)
    :=
    Z_{n,f}\left(
        (uk_n/n)^{1/d}
    \right)
    +
    Z_{n,g}\left(
        (uk_n/n)^{1/d}
    \right).
\]
By continuity,
\[
    \frac{\E[N_n(u)]}{k_n}
    \longrightarrow
    V_d(f(x)+g(x))u.
\]
Also, since \(N_n(u)\) is a sum of independent binomial random variables, we get
\[
    \frac{\Var(N_n(u))}{k_n^2}
    \leq
    \frac{\E[N_n(u)]}{k_n^2}
    \longrightarrow0.
\]
Hence
\[
    \frac{N_n(u)}{k_n}
    \longrightarrow
    V_d(f(x)+g(x))u
    \qquad\text{in probability}.
\]
Let
\[
    u_\star
    :=
    \frac{1}{V_d(f(x)+g(x))}.
\]
It follows, for every \(u\neq u_\star\), that
\[
    H_n\left(
        (uk_n/n)^{1/d}
    \right)
    \longrightarrow
    \indicator\{u<u_\star\}.
\]

Therefore, by the DCT,
\begin{align*}
    \lim_{n\to\infty}
    \E[B_{n,1}\mid X_n=x]
    &=
    V_df(x)
    \int_0^\infty
    \indicator\{u<u_\star\}\,du\\
    &=
    V_df(x)u_\star\\
    &=
    \frac{f(x)}{f(x)+g(x)}.
\end{align*}

Thus under \Cref{assumption::assumptions on number of nearest neighbors}, we have proved \eqref{eq:conditional-Bn1-limit}, i.e.
\[
    \E[B_{n,1}\mid X_n=x] \to \frac{f(x)}{f(x) + g(x)}
\]

which, by the DCT, gives

\[
    \E[B_{n,1}]
    \longrightarrow
    \int_{\R^d}
    \frac{f^2(x)}{f(x)+g(x)} ~ dx.
\]

The same argument with \(Y_n\) as the query point gives the second convergence. When conditioning on \(Y_n=x\), we have \(g(x)>0\) for \(G\)-almost every \(x\), and can therefore use the binomial count \(Z_{n,g}(r)\) to obtain the same tail bounds. Hence
\[
    \E[B_{n,2}]
    \longrightarrow
    \int_{\R^d}
    \frac{f(x)g(x)}{f(x)+g(x)}
    \,dx.
\]
Therefore,
\[
    \E[B_n]
    \longrightarrow
    \int_{\R^d}
    \frac{f^2(x)-f(x)g(x)}
         {f(x)+g(x)}
    \,dx
    =
    \delta(f,g).
\]
Consequently,
\[
    \E[T_n]
    =
    \frac1n\sum_{i=2}^n\E[B_i]
    \longrightarrow
    \delta(f,g).
\]

\subsubsection{Concentration of sum of conditional means}
\label[appendix]{section::concentration of sum of conditional means}
\begin{tcolorbox}

In this section, we show that the sum of the conditional means concentrates around its expectation. In particular, we establish
\begin{equation}
    \Var\left(\sum_{i=2}^n\mu_i\right)=O(n).
    \label{eq:conditional-means-variance-bound}
\end{equation}

\end{tcolorbox}

To this end, we first control the variances of the individual
conditional means. The following lemma provides the required bound. Its proof is deferred to the end of this section.

\begin{lemma}
\label{lemma::variance of conditional means under alternate}
There exists a constant \(C_d>0\), depending only on the dimension
\(d\), such that
\[
    \Var(\mu_i)\leq\frac{C_d}{i-1},
    \qquad i\geq 2.
\]
\end{lemma}

Using \Cref{lemma::variance of conditional means under alternate}
and the Cauchy--Schwarz inequality, we obtain
\begin{align*}
    \Var\left(\sum_{i=2}^n\mu_i\right)
    &=
    \sum_{i,j=2}^n\Cov(\mu_i,\mu_j)\\
    &\leq
    \sum_{i,j=2}^n
    \sqrt{\Var(\mu_i)\Var(\mu_j)}\\
    &=
    \left(\sum_{i=2}^n\sqrt{\Var(\mu_i)}\right)^2\\
    &\leq
    C_d\left(\sum_{i=2}^n\frac{1}{\sqrt{i-1}}\right)^2\\
    &=O(n).
\end{align*}
Consequently,
\[
    \Var\left(\frac{1}{n}\sum_{i=2}^n\mu_i\right)
    =O\left(\frac{1}{n}\right).
\]
We have previously established in
\Cref{section::convergence of sum of means to limiting value under alternate}
that
\[
    \E\left(\frac{1}{n}\sum_{i=2}^n\mu_i\right)
    =
    \frac{1}{n}\sum_{i=2}^n\E(\mu_i)
    \to\delta(f,g).
\]
Combining these two results gives
\[
    \boxed{
        \frac{1}{n}\sum_{i=2}^n\mu_i
        \longrightarrow\delta(f,g)
        \qquad\text{in }L^2.
    }
\]
This completes the proof of
\Cref{lemma::convergence of sum of conditional means under alternate}. We now prove \Cref{lemma::variance of conditional means under alternate}

\begin{proof}[Proof of \Cref{lemma::variance of conditional means under alternate}]

For \(1\leq r<i\), let \((X_r',Y_r')\) be an independent copy of
the observation pair \((X_r,Y_r)\), and let \(\mu_i^{(r)}\) denote
the version of \(\mu_i\) obtained by replacing \((X_r,Y_r)\) by
\((X_r',Y_r')\). By the Efron--Stein inequality,
\begin{align}
    \Var(\mu_i)
    &\leq
    \frac{1}{2}\sum_{r=1}^{i-1}
    \E\left[(\mu_i-\mu_i^{(r)})^2\right]
    \notag\\
    &=
    \frac{i-1}{2}
    \E\left[(\mu_i-\mu_i^{(1)})^2\right],
    \label{eq:ES-individual-conditional-means}
\end{align}
where the equality follows by observing that \(\mu_i\) is a symmetric function of the first \(i-1\) observation pairs. Fix \(r<i\), and define
\[
\Hcal_{r,i} := \sigma(X_{1:i-1},Y_{1:i-1},X_r',Y_r').
\]
Since the query pair \((X_i,Y_i)\) is independent of
\(\Hcal_{r,i}\), we have
\[
    \mu_i-\mu_i^{(r)}
    =
    \E\left[B_i-B_i^{(r)}\mid\Hcal_{r,i}\right].
\]
Consider the historical sample with the replacement pair included, defined as
\[
\Dcal_{i-1}^{+} := \Dcal_{i-1}\cup\{X_r',Y_r'\}.
\]

The quantities \(B_i, B_i^{(r)}\) are obtained by computing the \(k_i\)-nearest-neighbors of the same query pair \((X_i, Y_i)\) on the original and replaced historical samples. Further, the difference \(B_i - B_i^{(r)}\) can be nonzero only if the query pair interacts with the original or replaced pair in the respective nearest-neighbor graphs. Since the two samples can be obtained by removing two observations from \(\Dcal_{i-1}^{+}\), a \(k_i\)-nearest neighbor of a query point in either of these samples must be a \((k_i+2)\)-nearest neighbor of the query point in \(\Dcal_{i-1}^{+}\). Thus, we can focus our attention from two separate \(k_i\)-nearest-neighbor graphs to one single \(k_i+2\)-nearest-neighbor graph.

Let \(A_{r,i}\) denote the event that at least one of the
observations in
\[
    \{X_r,Y_r,X_r',Y_r'\}
\]
is a \((k_i+2)\)-nearest neighbor of either \(X_i\) or \(Y_i\)
in \(\Dcal_{i-1}^{+}\). Replacing one pair of historical observations changes each nearest-neighbor count by at most two. Thus,
\[
    |B_i-B_i^{(r)}|
    \leq
    \frac{4}{k_i}\indicator\{A_{r,i}\}.
\]
Taking conditional expectations gives
\[
    |\mu_i-\mu_i^{(r)}|
    \leq
    \frac{4}{k_i}\prob(A_{r,i}\mid\Hcal_{r,i}).
\]
Consequently,
\[
    \E\left[(\mu_i-\mu_i^{(r)})^2\right]
    \leq
    \frac{16}{k_i^2}
    \E\left[
        \prob(A_{r,i}\mid\Hcal_{r,i})^2
    \right].
\]
Let \((\widetilde X_i,\widetilde Y_i)\) be an independent ghost
query pair and let \(\widetilde A_{r,i}\) denote the event analogous
to \(A_{r,i}\), with \((X_i,Y_i)\) replaced by
\((\widetilde X_i,\widetilde Y_i)\). Conditional on \(\Hcal_{r,i}\),
the two events are independent and have the same probability.
Hence,
\begin{align}
    \E\left[(\mu_i-\mu_i^{(r)})^2\right]
    &\leq
    \frac{16}{k_i^2}
    \E\left[
        \prob(A_{r,i}\mid\Hcal_{r,i})
        \prob(\widetilde A_{r,i}\mid\Hcal_{r,i})
    \right]
    \notag\\
    &=
    \frac{16}{k_i^2}
    \prob(A_{r,i}\cap\widetilde A_{r,i}).
    \label{eq:conditional-mean-common-influence-bound}
\end{align}

The above probability concerns two separate \(k_i+2\)-nearest-neighbor graphs. Using a similar argument as above, we will now upper bound this probability by considering a single, slightly enlarged graph. Consider the further augmented sample
\[
    \Dcal_i^{++}
    :=
    \Dcal_{i-1}^{+}
    \cup
    \{X_i,Y_i,\widetilde X_i,\widetilde Y_i\},
\]
consisting of \(i+2\) i.i.d. observation pairs. On the event
\(A_{r,i}\cap\widetilde A_{r,i}\), both query pairs have a
\((k_i+5)\)-nearest-neighbor interaction with the set consisting
of the original and replacement \(r\)th pairs in the graph
constructed on \(\Dcal_i^{++}\). The probability of two pairs interacting with a common set of pairs is considered in \Cref{lemma::pair-set-common-nearest-neighbor}. Applying this result, we obtain
\[
    \prob(A_{r,i}\cap\widetilde A_{r,i})
    \leq
    C_d\frac{(k_i+5)^2}{i(i-1)}
    \leq
    C_d\frac{k_i^2}{i(i-1)},
\]
where the last inequality follows from \(k_i\geq1\). Combining the above bound with
\eqref{eq:conditional-mean-common-influence-bound} yields
\[
    \E\left[(\mu_i-\mu_i^{(r)})^2\right]
    \leq
    \frac{C_d}{i(i-1)}.
\]
Substituting this into
\eqref{eq:ES-individual-conditional-means} gives
\[
    \Var(\mu_i)
    \leq
    \frac{i-1}{2}\frac{C_d}{i(i-1)}
    \leq
    \frac{C_d}{i-1},
\]
completing the proof. In the entire proof we have allowed the constant \(C_d\) is to change between inequalities.

\end{proof}

\section{Technical results}

\label[appendix]{section::technical results}

We will require the following standard concentration inequality. In particular, we need it for the special case of binomial random variables.

\begin{lemma}[{\citet[Theorem 1.1]{DubhashiPanconesi2009}}]
\label{lemma::binomial bound}

Let \(X := \sum_1^n X_i\), where \(X_1, \ldots, X_n\) are independent random variables taking values in \([0,1]\). Then,
\begin{itemize}
\item For all \(t>0,\)
\[\prob\left(X > \E(X) + t\right) + \prob\left(X < \E(X)-t\right) \leq \exp(-2t^2/n).\]
\item For all \(\epsilon > 0,\)
\begin{align*}
    \prob\left(X > (1+\epsilon)\E(X)\right) \leq \exp\left(-\frac{\epsilon^2\E(X)}{3}\right),\\
    \prob\left(X < (1-\epsilon)\E(X)\right) \leq \exp\left(-\frac{\epsilon^2\E(X)}{2}\right).
\end{align*}
\end{itemize}

\end{lemma}

In the remainder of this section, we collect several bounds on nearest-neighbor influence probabilities. These results will be used to control how much the nearest-neighbor graph can change when one or more observations are removed or replaced.

Throughout, for a directed nearest-neighbor graph \(G\), let
\(\operatorname{NN}_G(z)\) denote the set of nearest neighbors of \(z\)
in \(G\). All distributions considered below have densities, so ties
occur with probability zero.

A \(k\)-nearest-neighbor graph has outdegree exactly \(k\) at every
vertex. We will also repeatedly use the standard geometric fact that
there exists a constant \(C_d<\infty\), depending only on the dimension,
such that the indegree of every vertex in a Euclidean \(k\)-nearest-
neighbor graph is at most \(C_dk\).

We begin with the case where all observations are i.i.d. from the same
distribution. This is relevant to the null hypothesis where the two distributions are assumed to be equal. The first result bounds the probability that two points have a common nearest neighbor.

\begin{lemma}
\label{lemma::common-nearest-neighbor}

Let \(Z_1,\ldots,Z_N\) be i.i.d.\ random vectors in \(\R^d\), and let
\(G_N\) be their \(k\)-nearest-neighbor graph. Then
\[
    \prob\left(
        Z_3\in\operatorname{NN}_{G_N}(Z_1),
        \;
        Z_3\in\operatorname{NN}_{G_N}(Z_2)
    \right)
    \leq
    C_d\frac{k^2}{N^2}.
\]
Here and below, \(C_d\) denotes a constant depending only on \(d\), whose
value may change from line to line.
\end{lemma}

\begin{proof}
Let
\[
    A_3
    :=
    \left\{
        j\neq3:
        Z_3\in\operatorname{NN}_{G_N}(Z_j)
    \right\}.
\]
The geometric indegree bound gives
\[
    |A_3|\leq C_dk
\]
deterministically. By exchangeability of the \(N-1\) indices other than
\(3\),
\[
    \binom{N-1}{2}
    \prob(1,2\in A_3)
    =
    \E\left[
        \binom{|A_3|}{2}
    \right].
\]
Therefore,
\[
    \prob(1,2\in A_3)
    \leq
    \frac{C_dk^2}{(N-1)(N-2)}
    \leq
    C_d\frac{k^2}{N^2},
\]
after enlarging \(C_d\) if necessary.
\end{proof}

The previous result can be extended by replacing the common nearest
neighbor by a common set of possible nearest neighbors.

\begin{lemma}

\label{lemma::set-common-nearest-neighbor}

Let \(Z_1,\ldots,Z_N\) be i.i.d.\ random vectors in \(\R^d\), let
\[
    S:=\{Z_1,\ldots,Z_m\},
\]
and let \(G_N\) be the \(k\)-nearest-neighbor graph on all \(N\) points.
For distinct \(r,s>m\),
\[
    \prob\left(
        \operatorname{NN}_{G_N}(Z_r)\cap S\neq\varnothing,
        \;
        \operatorname{NN}_{G_N}(Z_s)\cap S\neq\varnothing
    \right)
    \leq
    C_d\frac{m^2k^2}{(N-m)^2}.
\]

\end{lemma}

\begin{proof}

\label{proof::set-common-nearest-neighbor}

Let
\[
    A_S
    :=
    \left\{
        j>m:
        \operatorname{NN}_{G_N}(Z_j)\cap S\neq\varnothing
    \right\}.
\]
Each point in \(S\) can be a \(k\)-nearest neighbor of at most \(C_dk\)
points, and hence
\[
    |A_S|\leq C_dmk.
\]
Exchangeability of \(Z_{m+1},\ldots,Z_N\) gives
\[
    \binom{N-m}{2}
    \prob(r,s\in A_S)
    =
    \E\left[
        \binom{|A_S|}{2}
    \right].
\]
The result follows from the preceding deterministic bound.
\end{proof}

The preceding lemmas concern the setting where all observations are
drawn from the same distribution. In our analysis under the alternative,
we require an analogue of \Cref{lemma::set-common-nearest-neighbor}
for observations drawn from two different distributions.

Let
\[
    (Z_{i,1},Z_{i,2}),\qquad i=1,\ldots,N,
\]
be i.i.d.\ pairs, where
\[
    Z_{i,1}\sim P,
    \qquad
    Z_{i,2}\sim Q,
\]
and the two coordinates are independent. Here, \(P,Q\) are continuous
distributions on \(\R^d\). Nearest-neighbor graphs are constructed on
the pooled sample
\[
    \{Z_{i,a}:1\leq i\leq N,\ a\in\{1,2\}\}.
\]

While nearest-neighbor graphs connect individual observations, in the
two-distribution setting it is convenient to regard nearest-neighbor
relations as relations between pair indices. Given a nearest-neighbor
graph \(G\) on the pooled sample, define
\[
    \operatorname{NN}^{\mathrm{ind}}_G(j)
    :=
    \left\{
        i\neq j:
        Z_{i,\alpha}
        \in
        \operatorname{NN}_G(Z_{j,\beta})
        \text{ for some }
        \alpha,\beta\in\{1,2\}
    \right\}.
\]
Thus, index \(i\) is said to be a nearest neighbor of index \(j\) if
either component of pair \(i\) is a nearest neighbor of either component
of pair \(j\). This allows us to study the influence of a collection
of observation pairs on other pairs through the same geometric and
exchangeability arguments used above.

\begin{lemma}
\label{lemma::pair-set-common-nearest-neighbor}

Let \(G_N\) be the \(k\)-nearest-neighbor graph on the pooled sample
from the \(N\) pairs above, and let
\[
    S:=\{1,\ldots,m\}.
\]
For distinct \(r,s>m\),
\[
    \prob\left(
        \operatorname{NN}^{\mathrm{ind}}_{G_N}(r)
        \cap S\neq\varnothing,
        \;
        \operatorname{NN}^{\mathrm{ind}}_{G_N}(s)
        \cap S\neq\varnothing
    \right)
    \leq
    C_d\frac{m^2k^2}{(N-m)^2}.
\]
\end{lemma}

\begin{proof}
Let
\[
    A_S
    :=
    \left\{
        j>m:
        \operatorname{NN}^{\mathrm{ind}}_{G_N}(j)
        \cap S\neq\varnothing
    \right\}.
\]
The pairs indexed by \(S\) contain \(2m\) points, each of which can
be a \(k\)-nearest neighbor of at most \(C_dk\) points in the pooled
graph. Hence,
\[
    |A_S|\leq 2C_dmk.
\]
By exchangeability of the \(N-m\) pair indices outside \(S\),
\[
    \binom{N-m}{2}
    \prob(r,s\in A_S)
    =
    \E\left[
        \binom{|A_S|}{2}
    \right].
\]
The result follows from the preceding deterministic bound, after absorbing the constant factors into \(C_d\).
\end{proof}

\section{Data-dependent selection of neighborhood sizes}

\label[appendix]{section::data dependent selection of neighborhood size}

The test defined in \Cref{section::description of new two sample test} assumes equal sample sizes. In \Cref{section::unequal sample sizes} we proposed variants of this test for unbalanced sample sizes. In all these procedures, we assumed that the sequence \(\{k_i\}_i\) of neighborhood sizes was fixed before observing the sample. However, the martingale framework also accommodates choosing the neighborhood sizes in a data-dependent manner. For the martingale property to hold, \(k_i\) need not be deterministic. It must simply be measurable with respect to \(\mathcal F_{i-1}\), the information available before observing the \(i\)-th pair of observations. Under the null hypothesis, conditioning on \(\mathcal F_{i-1}\) then fixes both the historical observations and the choice of \(k_i\), so that the martingale difference property continues to hold. The accumulated score \(T_n\), the variance estimate \(\sigma_n^2\) and the resulting studentized statistic are then defined in an identical manner.

We investigate one such adaptive procedure here. We begin with a fixed collection of candidate neighborhood sizes

\[ \Kcal = \{{\bf k}_1, \ldots, {\bf k}_m\}.\]

For each time point \(i\), we will select the neighborhood size \(k_i\) from the set of candidates \(\Kcal\) using the data observed upto time \(i-1\). This is done as follows. Having observed \(X_{1:(i-1)}, Y_{1:(i-1)}\), we apply the conventional nearest-neighbor two-sample test to these observations, separately for each \({\bf k} \in \mathcal K\). The resulting permutation tests give a \(p\)-value for neighborhood size \({'bf k}\), which we denote by \(p_{i-1}({\bf k})\). We then set

\[
    k_i = \arg\min_{k \in \mathcal K} p_{i-1}(k),
\]

with ties broken according to a fixed deterministic rule. Thus, \(k_i\) is selected from the candidate set by checking which neighborhood size seems to give the most powerful test on the historical sample. Rather than updating the choice of \(k_i\) for each new time point, one can instead use an updated choice of neighborhood size for a continuous block of time before performing the next update.

\begin{figure}[htbp]
    \centering
    \includegraphics[width=0.5\linewidth]{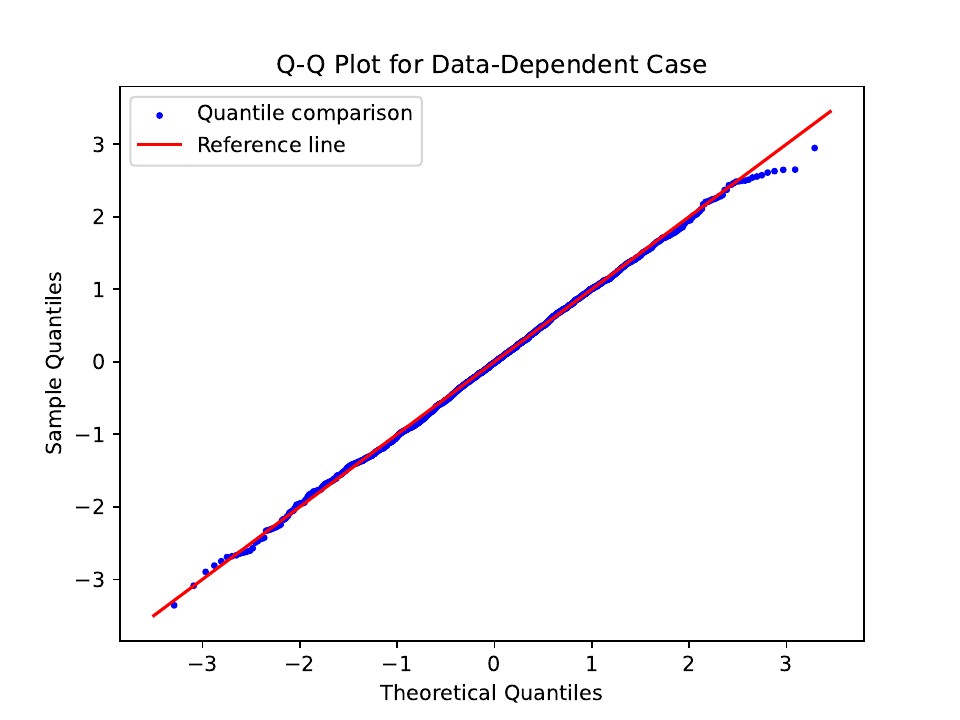}
    \caption{Data dependent Q--Q plot}
    \label{fig::Data dependent QQ plot}
\end{figure}

In \Cref{fig::Data dependent QQ plot}, we present the results of one such experiment on data-dependent selection of the neighborhood size. For this experiment, we considered both samples coming from \(\normal(0,I_5)\) distribution with 250 samples in each group. The candidate set was taken to be \(\Kcal = \{1, 2, 5, 10, 20, 30\}\) and the choice of \(k_i\) was updated every 25 steps. With this setting, we conduced 2000 Monte Carlo trials and \Cref{fig::Data dependent QQ plot} contains the resulting Q--Q plot comparing the finite sample distribution of the test statistic with the standard normal distribution. While limited in scope, this experiment suggests that the test statistic continues to be asymptotically normal even in this setting.

\end{document}